\documentclass{amsart}

\usepackage{multicol}

\usepackage{amsmath,amssymb,amsthm}
\usepackage{fullpage}
\usepackage{stmaryrd}
\usepackage[protrusion=true,expansion=true]{microtype}
\usepackage{hyperref}
\usepackage[multiple]{footmisc}
\usepackage{cleveref}

\usepackage{widetext}

\usepackage{tikz}
\usetikzlibrary{positioning}  %
\usetikzlibrary{decorations.pathreplacing}  %
\usetikzlibrary{decorations.pathmorphing, decorations.pathreplacing, decorations.shapes,}

\usepackage{todonotes}

\newcommand{\F}{\mathbb F}
\newcommand{\G}{\mathbb G}
\renewcommand{\P}{\mathcal P}
\renewcommand{\S}{\mathbb S}
\newcommand{\W}{\mathbb W}

\newcommand{\Z}{\mathbb Z}
\newcommand{\Moneone}{M{}^1_1}

\DeclareMathOperator{\Gal}{Gal}
\DeclareMathOperator{\tlog}{tlog}

\renewcommand{\>}{\rangle}
\newcommand{\co}{\colon\thinspace}
\renewcommand{\phi}{\varphi}
\renewcommand{\doteq}{\mathbin{\dot{=}}}
\newcommand{\Gmplus}{+_{\widehat \G_m}}
\newcommand{\Gmminus}{-_{\widehat \G_m}}
\newcommand{\logGm}{\log_{\widehat \G_m}}
\newcommand{\rdet}{\mathrm{rdet}}
\newcommand{\Psyl}{P_2^1} %

\renewcommand{\epsilon}{\varepsilon}

\newcommand{\ps}[1]{\llbracket {#1} \rrbracket}

\newtheorem{theorem}{Theorem}
\newtheorem{lemma}[theorem]{Lemma}
\newtheorem{proposition}[theorem]{Proposition}
\theoremstyle{definition}
\newtheorem{definition}[theorem]{Definition}

\theoremstyle{remark}
\newtheorem{remark}[theorem]{Remark}

\title{$H^* \Moneone$ via Devinatz--Hopkins}
\author{%
Eric C.\ Peterson,
Paul VanKoughnett
}

\begin{document}

\maketitle

\begin{multicols}{2}

\begin{abstract}
    We reproduce the calculation by Shimomura et al.\ of $H^* \Moneone$ using Devinatz and Hopkins's analysis of the Morava stabilizer group's crystalline representation.
\end{abstract}

Motivated by insights of Quillen~\cite{Quillen} and of Morava~\cite{Morava}, Miller, Ravenel, and Wilson~\cite{MRW} kicked off the calculational study of the cohomology of certain periodic Hopf algebroids filtering the $BP_* BP$ Hopf algebroid and approximating the stable homotopy groups of spheres.
Many others have since taken up this banner; in this note we focus on a thread pursued by Shimomura~\cite{Shimomura} and various collaborators~\cite{ShimomuraTamura} (see also~\cite[Section 3]{Behrens}) analyzing $H^* \Moneone$.
A careful read of their work turns up these key qualitative features (cf.~\cite{MJHvOne, MJHvnMinusOne}):
\begin{enumerate}
    \item The differentials are inductive: each determines the next through Frobenius and fix-ups.
    \item These fix-ups are themselves static, in the sense that the same classes reappear, and their roles are fully determined by a finite truncation of the larger Hopf algebroid.
    \item The projection $v_2^{-1} (BP_* / p)^\wedge_{I_2} \to M{}_2^0$ induces an isomorphism on cohomology when restricted to internal degree zero.
\end{enumerate}
Morava's methods~\cite{Morava} also demonstrated a connection to the cohomology of $p$--adic Lie groups with coefficients twisted by certain representations coming from the arithmetic of $1$--dimensional formal groups.
One might hope that this contact with Lie theory can be leveraged into a more conceptual understanding of, e.g., the points above.
In the case of the Honda group law, Devinatz and Hopkins~\cite{DH} leveraged a form of Dieudonn\'e theory to extract formulas for the action the Morava stabilizer group on the Lubin--Tate ring.
This gives us a setting in which we can probe both of these directions at once, using their explicit presentation to verify these same phenomena in the Lie-theoretic setting and, hopefully, spot the conceptual reasons which underpin them.

We present here a complete large-prime calculation of $H^*(\G_2; E_2^* / p)$, which is $\F_p$--dual to $H^* \Moneone$.
We use almost exclusively the machinery of Devinatz and Hopkins, taking pains to involve few other sources, in the hopes that this better highlights the essential pieces of the calculation if one were to pursue its analogues at higher height.%
\footnote{%
We initially aimed to make the calculation entirely automatic via a computer algebra system.
We didn't achieve this, but keeping it in mind did help us hew to the goal of simplicity.
A reader can still discern this underlying attitude in the main text.
(We did make heavy use of a CAS to cross-check our results; see \url{https://chromotopy.org/latex/papers/v1-bss.nb}.)
}
Unfortunately, we don't ourselves reach any conclusions about ``why'' the cohomology of the Lubin--Tate representation behaves as it does, or whether insisting on such nice behavior controls the space of possible representations, but we hope that this calculation and the questions it inspired (see \Cref{Discussion}) are useful fodder for the next researcher.

We advise the reader to keep a second copy of this paper open to the treasure maps in \Cref{Illustrations}.

\subsection*{Acknowledgements}

Thanks first to Mike Hopkins for suggesting the project and ferrying it along in its earliest stages, back in 2014--16.
(His formulation was more encompassing than the calculation here; see \Cref{Discussion}.)
We benefited from helpful consultations with Agn\`es Beaudry and Mark Behrens, two experts in this line of work.
Thanks to Tobias Barthel, Jeremy Hahn, and Robert Smith for listening to us chatter on about this.
Finally, the first author thanks Samrita Dhindsa for indulging this unusual hobby.

\subsection*{Conventions}

We prefer to write $p$--adic integers by ascending divisibility, as in $-5+p+p^2-3p^4$.
Whenever convenient, we take $p \gg 0$.

\subsection*{AI disclosure}

In March 2026, ECP tried for a bit to use LLMs to get help with some of the arguments, but they only gave bad advice.
After the paper was finished, we did use them to code a companion visualization: \url{https://chromotopy.org/latex/papers/v1-bss.html}.

\section{Formulae}

\subsection{The cobar complex}
In order to fix definitions, we rapidly recount a presentation of group cohomology.
Given a group $G$ and a $G$--representation $V$, we define a cochain complex $C^*(G; V)$ with objects
\[C^n(G; V) = \{f\co G^{\times n} \to V \mid \text{$f$ continuous}\}\]
and differentials given by
\begin{align*}
& \hspace{-1em} \delta(f)(g_1, \ldots, g_{n+1}) \\
& = g_1 \cdot f(g_2, \ldots, g_{n+1}) \\
& + \sum_{j=1}^n (-1)^j f(g_1, \ldots, g_j g_{j+1}, \ldots, g_{n+1}) \\
& + (-1)^{n+1} f(g_1, \ldots, g_n).
\end{align*}

\begin{remark}
When $V$ is a characteristic $p$ ring and $G$ acts on it through ring maps, $C^*(G; V)$ acquires an action of Frobenius which descends to a \textit{zeroth power operation} $\P^0$ on $H^*(G; V)$.
This operation satisfies
\begin{align*}
\P^0(x + y) & = \P^0(x) + \P^0(y), &
\P^0(x y) & = \P^0(x) \P^0(y)
\end{align*}
on cochains and cohomology classes alike.
It is also compatible with the cochain differential $\delta$.
\end{remark}

\begin{definition}
A filtration on $V$ by $G$--subrepresentations gives rise to a spectral sequence in the usual way.
If $V$ is a ring, $G$ acts through ring maps, and the filtration is given by the cyclic ideals generated by powers of an invariant element $x$, then the resulting spectral sequence is called the $x$--Bockstein spectral sequence: \[H^*(G; V/x) \otimes k\ps{x} \Rightarrow H^*(G; V^\wedge_x).\]
\end{definition}

\begin{remark}
Write $f = f' + o(1+m)$ to denote that $f - f'$ lies in $(x)^{1+m}$.
For a cochain $f \in C^*(G; V)$ representing a cohomology class $[f] \in H^*(G; V/x)$, if its differential satisfies \[\delta(f) = x^m f' + o(1+m),\] then it entails the $x$--Bockstein differential \[d_m [f] = x^m [f'].\]
Conversely, an $x$--Bockstein differential $d_m [f] = x^m [f']$ entails the existence of \emph{some} cochain $f'' \sim f$ with $\delta f'' = x^m f' + o(1+m)$.
\end{remark}

\begin{definition}
If the ring representation $V$ is characteristic $p$, then $\P^0$ acts on the entire $x$--Bockstein spectral sequence.
It intertwines the differentials in the spectral sequence according to \[\P^0 d_n v = d_{np} \P^0 v.\]
\end{definition}

\begin{definition}
For two cochains $f \in C^p(G; V)$, $f' \in C^q(G; W)$, their external product $f \otimes f' \in C^{p+q}(G; V \otimes W)$ is given by
\begin{align*}
& \hspace{-1em} (f \otimes f')(g_1, \ldots, g_{p+q}) = \\
& f(g_1, \ldots, g_p) \otimes (g_1 \cdots g_p) \cdot f'(g_{p+1}, \ldots, g_{p+q}).
\end{align*}
In the case that $V$ is a ring-representation of $G$ and $f$, $f'$ are both cochains for it, then their cup product $f \smile f'$ is given by pushing forward $f \otimes f'$ along $\mu\co V \otimes V \to V$.
\end{definition}

\begin{lemma}[Leibniz]\label{CochainLeibniz}
There is a cochain-level equality \[\delta(f \smile f') = (\delta f) \smile f' + (-1)^p f \smile \delta f'. \qed\]
\end{lemma}

\begin{remark}
In the case of a $0$--cochain, the differential rearranges as $g \cdot f = (\delta f)(g) + f$.
In the case of two $0$--cochains, the Leibniz law distinguishes the cup product and the pointwise product:
\begin{align*}
\delta(f \smile f')(g) & = ((\delta f) \smile f')(g) + (f \smile \delta f')(g) \\
& = (\delta f)(g) (g \cdot f') + f(\delta f')(g) \\
& = ((\delta f) f' + f (\delta f') + (\delta f)(\delta f'))(g).
\end{align*}
\end{remark}

\begin{remark}\label{InvariantElementRemark}
If $x$ is a $G$--invariant element (i.e., $\delta x = 0$ as cochains), the Leibniz formula gives $\delta(x^N f) = x^N \delta f$, so that the differentials in the $x$--Bockstein spectral sequence become $x$--linear.
\end{remark}

\begin{definition}
We write $x \doteq y$ as an abbreviation for $x = j y$ for some unit $j \in k^\times$.
Most often we deploy it to describe $d v^N$ for a $0$--class $v$ and $p \nmid N$: \[d(v^N) = N v^{N-1} d v \doteq v^{N-1} d v.\]
\end{definition}

\subsection{Witt formulae}
We write $k = \F_{p^2}$.
The group $\G_2$ can be taken to be a semidirect product \[1 \to \S_2 \to \G_2 \to \Gal(k / \F_p) \to 1,\] where $\Gal(k / \F_p) \cong C_2$ is generated by the Frobenius $\phi$ and $\S_2$ is given by the units in an associative algebra \[\S_2 = \left(\left.\W_p(k)\<F\> \middle/ \left( \begin{array}{c} F^2 = p, \\ Fw = w^\phi F \end{array} \right) \right.\right)^\times.\]
Here $F$ is the geometric Frobenius and $\phi$ is the lift of the Frobenius on $k$ to the $p$--typical Witt ring $\W_p(k) \cong \Z_{p^2}$.
Every element $g \in \G_2$ can be expressed as $(\alpha + \beta F, \sigma)$, where $\sigma \in \Gal(k / \F_p)$ is an automorphism and the elements $\alpha, \beta \in \W_p(k)$ are Witt vectors.
Such elements $g_1, g_2 \in \S_2$ multiply as
\begin{align*}
g_1 g_2 & = (\alpha_1 + \beta_1 F) (\alpha_2 + \beta_2 F) \\
& = (\alpha_1 \alpha_2 + \beta_1 \beta_2^\phi p) + (\alpha_1 \beta_2 + \beta_1 \alpha_2^\phi)F \\
& = \left(\begin{array}{cc}\alpha_1 & \beta_1\end{array}\right) \left(\begin{array}{cc} \alpha_2 & \beta_2 \\ \beta_2^\phi p & \alpha_2^\phi \end{array}\right).
\end{align*}

It is often useful to invoke a modified presentation of individual elements $g \in \S_2$.
The Teichm\"uller character is a function $\omega\co k \to \W_p(k)$, defined for $x \in k$ by picking any lift $\chi \in \W_p(k)$ and setting \[\omega(x) = \lim_{j \to \infty} (\chi^{\phi^{-j}})^{p^j}.\]
It has many convenient properties: it is independent of the choice of lift $\chi$, it is a section of the projection $\W_p(k) \to k$, it is multiplicative, and it is additive modulo $p$.
This function can be used to uniquely represent an element $g \in \S_2$ as \[g = \omega(a) F^0 + \omega(b) F^1 + \omega(c) F^2 + \cdots .\]
We refer to $a, b, c, \ldots\co \S_2 \to k$ as \textit{Dieudonn\'e functionals}.
They appear naturally when projecting algebraic expressions of Witt elements to the residue field.

In particular, if $g = \alpha + 0 \cdot F$ is an element of $\W_p(k)^\times \le \S_2$, we have the expression
\[
\alpha = \omega(a) p^0 + \omega(c) p^1 + \omega(e) p^2 + \dotsb.
\]
The functionals $a, c, e, \dotsc: \W(k) \to k$ will be referred to as \textit{Witt functionals}.%
\footnote{
Neither of these names is standard.
}
The standard Witt vector addition and multiplication formulas give rise to multiplication formulae for the Dieudonn\'e functionals:
\begin{align*}
a(g_1g_2) & = a_1a_2, \\
b(g_1g_2) & = a_1b_2 + b_1a_2^\phi, \\
c(g_1g_2) & = a_1c_2 + c_1a_2 + b_1b_2^\phi, \\
d(g_1g_2) & = a_1d_2 + c_1b_2 + b_1 c_2^\phi+ d_1a_2^\phi \\
& \quad \quad - C^p(a_1^\phi b_2^\phi, b_1^\phi a_2).
\end{align*}
Here we have introduced the expression \[C^p(x_1, \ldots, x_n) = \frac{1}{p}\left((x_1 + \cdots + x_n)^p - \sum_j x_j^p\right).\]
The bivariate version $C^p(x, y)$ appears in Lazard's $2$--cocycles, but we will soon encounter the multivariate versions too.

\subsection{Splittings}\label{Splittings}

Before proceeding to action formulae, we make a reduction among the kinds of elements which we must consider.
The \textit{reduced determinant} is \[\rdet\co \S_2 \xrightarrow{\det} \Z_p^\times \to \Z_p^\times/C_{p-1} = (1 + p\Z_p)^\times.\]
We use this map to define two kernel sequences:%
\footnote{%
$\Psyl$ is often called $S_2^1$, with a non-boldface $S$, in the literature.%
}
\[1 \to \S_2^1 \to \S_2 \xrightarrow{\rdet} (1 + p\Z_p^\times) \to 1,\]
\[1 \to \Psyl \to \S_2^1 \xrightarrow{a} k^\times \to 1.\]
Since $|k^\times|$ is prime to $p$, the second sequence directly extracts the cohomology of $\S_2^1$ from that of $\Psyl$:
\[H^*(\S_2^1, E_*/(p)) = H^*(\Psyl, E_*/(p))^{k^\times}.\]
Similarly, as long as $p > 2$, $\Gal(k/\F_p) \cong C_2$ is prime to $p$ and can be reintroduced at the end of the computation to extract $\G_2$--cohomology from $\S_2$--cohomology.
As for the first sequence, we observe the following:

\begin{proposition}
When $p > 2$, the first exact sequence admits a central splitting, \[\S_2 \cong \S_2^1 \times (1 + p\Z_p)^\times,\] in which the $(1 + p\Z_p)^\times$ factor acts trivially on $E_*/(p).$
\end{proposition}
\begin{proof}
Given $\gamma \in (1 + p\Z_p)^\times$, let $\sqrt{\gamma}$ be the square root of $\gamma$ which is congruent to 1 mod $p$: \[\sqrt{1 + py} = \sum_{n \ge 0} \binom{1/2}{n} (py)^n \in (1 + p\Z_p)^\times.\]
The map sending $\gamma$ to $\sqrt{\gamma} \in \Z_p^\times$, regarded as an element of $\S_2$, is a central splitting of $\rdet$.

The elements $\sqrt{\gamma}$ act on the base formal group by the $\sqrt{\gamma}$-series, which extends functorially to an automorphism of every deformation, hence acts trivially on the deformation ring (and also, mod $p$, acts trivially on the invariant differentials).
\end{proof}

\noindent
It follows that the cohomology of $\Psyl$ is the only difficult part of the computation.
In terms of the elements themselves, for $g \in \Psyl$ we have won the relations $a(g) = 1$ and $\rdet(g) = 1$, which entail
\begin{align*}
1 + 0 \cdot p & = \alpha \alpha^\phi - \beta \beta^\phi p \\
& \equiv 1 + (c + c^\phi - b b^\phi) p \pmod{p^2}.
\end{align*}

\begin{remark}[{cf.~\cite[5.3]{OkaShimomura}}]
The above quantity \[\zeta(g) = \frac{c}{a} + \frac{c^\phi}{a^{\phi}} - \frac{b b^\phi}{a a^\phi}\] defines a $1$--cocycle for $\S_2$ on $E_2^0 / p$.
It is the main difference between $\S_2^1$--cohomology and $\S_2$--cohomology.
\end{remark}

\subsection{An invariant element in positive degree}

We put ourselves in the situation of \Cref{InvariantElementRemark} by producing an invariant element of positive degree.

\begin{lemma}
The element \[v_1 = u_1u^{1-p} \in E_{2p-2}/(p)\] is invariant under the $\G_n$-action.
\end{lemma}
\begin{proof}
This is proved directly from Devinatz and Hopkins's definition of the action of $\G_n$ on $E_*$~\cite[Section 1]{DH}.
Recall that $E_0 = \W_p\ps{u_1}$ carries the $p$-typical formal group law $\widehat{F}$ lifting the height 2 Honda formal group law $\Gamma$ over $k$.
It satisfies \[[p]_{\widehat{F}}(x) \equiv u_1 x^p + \cdots \pmod{p, x^{1+p}}.\]
Our goal is to ``act by $g \in \mathrm{Aut}_k(\Gamma)$'' on this expression.

To access the action, recall from \cite[(1.4)]{DH} the functor $\mathrm{lifts}_\Gamma^*$ on complete local rings $A$, \[\mathrm{lifts}_\Gamma^*(A) = \frac{\{(\text{$F$ a deformation of $\Gamma$ to $A$}, u \in A^\times)\}}{\text{$\star$-isomorphism}},\] where a $\star$-isomorphism $(F, u_F) \to (G, u_G)$ is an isomorphism $\phi\co F \to G$ of formal group laws over $A$ which reduces to the identity mod the maximal ideal of $A$ and for which $u_F = \phi'(0) \cdot u_G$.
This functor is represented by $E_* = \W_p\ps{u_1}[u^{\pm 1}]$: to $f\co E_* \to A$ we associate the pair $(f^*\widehat{F}, f(u)) \in \mathrm{lifts}_\Gamma^*(A)$.
The action of $\mathrm{Aut}_k(\Gamma)$ on $E_*$ comes from an action on $\mathrm{lifts}_\Gamma^*$: given an element of $\mathrm{Aut}_k(\Gamma)$ presented as $g \in k\ps{x}$, choose any lift $\widehat{g} \in x\W_p\ps{x}$ of $g$.
Then for $(F, u_F) \in \mathrm{lifts}_\Gamma^*(A)$, \[(F, u_F)\cdot g = (\widehat{g}^{-1}(F), \widehat{g}'(0) \cdot u_F),\] where \[x +_{\widehat{g}^{-1}(F)} y = \widehat{g}^{-1}(\widehat{g}(x) +_F \widehat{g}(y)).\]

For an arbitrary formal group law $F$ over a complete local ring $R$ of characteristic $p$, write \[[p]_F(x) \equiv A(F) x^p \pmod{x^{1+p}}.\]
If $\phi\co F \to G$ is an isomorphism of two laws, then \[\phi'(0) A(F) = A(G) \phi'(0)^p.\]
If $\phi\co F \to G$ is a $\star$-isomorphism between two deformations, then $A(F) u_F^{1-p}$ absorbs the differential and is thus an invariant quantity on $\star$-isomorphism classes.
In the universal case, \[A(\widehat F) u^{1-p} = u_1 u^{1-p} = v_1,\] and $\G_n$ acts through such $\star$--isomorphisms.
\end{proof}

\subsection{Coordinate change formulae}
The action of $\G_2$ on the ring $E_2^* = \W(k)\ps{u_1}[u^\pm]$ is very complicated, and we now recount Devinatz and Hopkins's description where fidelity can be ``added to taste''.
They show that there is an action of $\G_2$ on the alternative ring $\W(k)\ps{w_1}[w^\pm]$, which for an element $(\alpha + \beta F) \in \S_2 \le \G_2$ is given by the formulas
\begin{align*}
g \cdot w & = \alpha w + \beta^\phi w w_1, \\
g \cdot (ww_1) & = \alpha^\phi ww_1 + p \beta w.
\end{align*}
They show that these two representations become isomorphic upon passing to a divided power envelope, and they give a recursive construction of the isomorphism, beginning with the following elements:
\begin{align*}
m_{< 0} & = 0, \\
m_0 & = 1, \\
pm_k & = m_{k-2} + m_{k-1} u_1^{p^{k-1}},
\end{align*}
The first few such are
\begin{align*}
m_0 & = 1, &
p m_1 & = u_1, \\
p m_2 & = 1 + p^{-1} u_1^{1+p}, &
p^2 m_3 & = u_1 + u_1^{p^2} + p^{-1} u_1^{1+p+p^2}.
\end{align*}
These determine elements
\begin{align*}
f & = \lim_{i \to \infty} p^i m_{2i}, &
f_1 & = \lim_{i \to \infty} p^i m_{2i-1},
\end{align*}
which we find to be
\begin{align*}
f & = 1 + p^{-1} u_1^{1+p} + o(p^3), &
f_1 & = u_1 + o(p^2),
\end{align*}
where we have used the notation $x = y + o(m)$ to denote $x - y \in \{\sum_j x_j u_1^j \mid \nu_p(a_j) +j \ge m\}$.
This is a device to truncate the rational calculation in a way that descends to a truncated calculation mod--$p$.%
\footnote{%
Recall that $p$ is inverted at the moment, so can contribute negatively to the degree!---but, in the Theorem, not too negatively.
}%

\begin{theorem}[{\cite[Theorem 4.4]{DH}}]\label{MainDHTheorem}
There is a continuous isomorphism of $\G_2$--representations
\[\W_p(k)\langle\!\langle w_1 \rangle\!\rangle[w^\pm] \to \W(k)\langle\!\langle u_1 \rangle\!\rangle [u^\pm]\]
given by
\begin{align*}
w & \mapsto u f, &
ww_1 & \mapsto u f_1,
\end{align*}
where the double angle brackets indicate the divided power completion,
\[  \W_p(k)\langle\!\langle x\rangle\!\rangle = \W_p(k)\ps{x, x^p/(p!), x^{p^2}/(p^2!), \ldots}^\wedge_p. \qed   \]
\end{theorem}

\noindent
This coordinate transformation thus produces a (partial) formula for the $\G_2$--action on $E_2^*$.

\subsection{Action formulae}\label{ActionFormulaeSection}

Now we partially expand the formula for $g = \alpha + \beta F \in \Psyl$ acting on $E_*/(p)$.
(In particular, we reduced from $\S_2$ to $\Psyl$ to remove $a$ from these expressions.)
We begin with
\begin{align*}
w & = u + p^{-1} u u_1^{1+p} + o(p^3), \\
ww_1 & = uu_1 + o(p^2).
\end{align*}
The second equation is simple to invert: \[uu_1 = ww_1 + o(p^2),\] but the first equation must be approached more delicately:
\begin{align*}
u & = w - p^{-1} u^{-p} (uu_1)^{1+p} + o(p^3) \\
& = w - p^{-1} u^{-p} (ww_1)^{1+p} + o(-1 + p + p^2) \\
& = w - p^{-1} w^{-p} (ww_1)^{1+p} + o(2p),
\end{align*}
where we have used the Landau term to consume any series expansions.
With this in hand, then we may then compute%
\begin{align*}
g \cdot (uu_1) & = g \cdot (ww_1 + o(p^2)) \\
& = \alpha^\phi ww_1 + p \beta w + o(p^2) \\
& = \alpha^\phi uu_1 + p \beta (u + p^{-1} u u_1^{1+p}) + o(p^2) \\
& \equiv uu_1 + b uu_1^{1+p} + o(p^2) \pmod{p} \\
& \equiv uu_1 (1 + b u_1^p) + o(p^2) \pmod{p},
\end{align*}
and the more complicated%
\footnote{%
At the first appearance of $\equiv$ we have removed some terms whose $p$--contribution is so high that they cannot appear once we pass to working modulo $p$, even though this particular expression still has a $p^{-1}$ in it \emph{and} those terms may not actually be subsumed by ``$o(2p)$''.
Forgive us, reader.
}
\begin{widetext}
\begin{align*}
g \cdot u %
& = g \cdot (w - p^{-1} ww_1^{1+p} + o(2p)) \\
& = (\alpha w + \beta^\phi ww_1)
- p^{-1} (\alpha w + \beta^\phi ww_1)^{-p} (\alpha^\phi ww_1 + p \beta w)^{1+p}
+ o(2p) \\
& = \alpha u + \beta^\phi uu_1 + p^{-1} \alpha u u_1^{1+p}
- p^{-1} (\alpha u + \beta^\phi uu_1 + p^{-1} \alpha u u_1^{1+p})^{-p}
(\alpha^\phi uu_1 + p \beta u + \beta u u_1^{1+p})^{1+p}  + o(2p) \\
& = \alpha u + \beta^\phi uu_1 + p^{-1} \alpha u u_1^{1+p}
- p^{-1} \frac{(\alpha^\phi)^{1+p}}{\alpha^p} u \left(1 + \frac{\beta^\phi}{\alpha} u_1 \right)^{-p}
\left(u_1 + p \frac{\beta}{\alpha^\phi} + \frac{\beta}{\alpha^\phi} u_1^{1+p}\right)^{1+p} + o(2p) \\
& \equiv u + b^\phi uu_1 - b u u_1^p + p^{-1} \alpha u u_1^{1+p}
- p^{-1} \frac{(\alpha^\phi)^{1+p}}{\alpha^p} u u_1^{1+p} \left(1 + \frac{\beta^\phi}{\alpha} u_1 \right)^{-p} + o(2p) \\
& \equiv u\Big(1 + b^\phi u_1 - b u_1^p + (c - c^\phi) u_1^{1+p}
+ \tlog\left( b^\phi u_1 \right) u_1^{1+p}\Big) + o(2p).
\end{align*}
\end{widetext} \noindent
where we have invoked the special function ``$\tlog$'', to be discussed next.

\begin{remark}\label{FirstFrobenius}
Call the series factor calculated above $q(g)$, i.e., $g \cdot u = u q(g)$.
The mod--$p$ invariance of $v_1 = (u u_1) u^{-p}$ entails $g \cdot uu_1 = uu_1 q(g)^p$, which is the first place that Frobenius enters the story, and it explains the sparseness of the action on $uu_1$.
\end{remark}

\subsection{The truncated logarithm}\label{TruncatedLogSection}
Throughout, we will repeatedly encounter the the \textit{truncated logarithm} \[\tlog(x) = \sum_{j=1}^{-1+p} \frac{(-1)^{j-1}}{j} x^j,\] whose name comes from the rational logarithm \[\log_{\widehat \G_m} = \sum_{j=1}^\infty \frac{(-1)^{j-1}}{j} x^j\] for the formal group law \[x \Gmplus y = x + y + xy = -1 + (1 + x)(1 + y).\]
This series enjoys some pleasant properties:

\begin{lemma}
$\tlog$ is partially additive:
\begin{align*}
& \hspace{-1em} \tlog(x \Gmplus y) \\
& = \tlog(x) + \tlog(y) \\
& \quad - C^p(x, y, xy) + x^p \tlog y + y^p \tlog x + o(2p),
\end{align*}
and
\begin{align*}
\tlog(\Gmminus x) & = -\tlog(x) \\
& \quad + C^p(-x, x^2, -x^3, \ldots, -x^p) + o(2p). \qedhere \popQED
\end{align*}
\end{lemma}
\begin{proof}
The full, rational logarithm satisfies the exact identity \[\logGm(x) + \logGm(y) = \logGm(x \Gmplus y).\]
Working modulo terms of degree $2p$ and collecting terms in degrees below, equal to, and above $p$, we find
\begin{align*}
0 & = \logGm(x) + \logGm(y) - \logGm(x \Gmplus y) \\
& = (\tlog x + \tlog y - \tlog(x \Gmplus y)) \\
& \quad + p^{-1}((x \Gmplus y)^p - x^p - y^p) \\
& \quad + x^p \tlog x + y^p \tlog y \\
& \quad - (x^p + y^p) \tlog(x \Gmplus y) + o(2p).
\intertext{%
It is harmless to subtract $(xy)^p$ from the term with a denominator, since it is absorbed by the $o(2p)$, which yields $C^p(x, y, xy)$.
Finally, recursively substituting \[\tlog(x \Gmplus y) = \tlog x + \tlog y + o(p)\] in for the last term yields%
}
& = (\tlog x + \tlog y - \tlog(x \Gmplus y)) - C^p(xy, x, y) \\
& \quad + (x^p \tlog y + y^p \tlog x) + o(2p).
\end{align*}
The formal inverse identity is entirely similar.
\end{proof}

It also makes the following more exotic appearance:
\begin{lemma}
The truncated logarithm is related to the reciprocal series by
\[(1 + x)^{-p} \equiv 1 - p \tlog(x) \pmod{p^2, x^p}.\]
\end{lemma}
\begin{proof}
We will demonstrate the equivalent identity
\[1 - (1 - x)^{-p} \equiv p \logGm(-x) \pmod{p^2, x^p}.\]
Begin with the Taylor series identity
\begin{align*}
1 - (1 - x)^{-p} & = \sum_{j=1}^\infty \binom{j+p-1}{p-1} x^j. \\
\intertext{Project and apply Wilson's identity to the coefficient:}
& \equiv p \sum_{j=1}^{p-1} \frac{1}{j} x^j \pmod{p^2, x^p} \\
& = p \log_{\widehat \G_m}(-x).
\qedhere
\end{align*}
\end{proof}

\subsection{Cohomology mod the maximal ideal}\label{ModMaxIdeal}

From now on, assume $p \ge 5$, so that the splittings of \Cref{Splittings} exist and the pro-$p$ group $\Psyl$ is torsion-free. The input to the Bockstein spectral sequence is
\[
H^*(\G_2; E_*/(p, u_1)) = H^*(\G_2; k[u^{\pm 1}]).
\]
By the results of \Cref{Splittings}, we primarily need the cohomology of $\Psyl$. By \Cref{ActionFormulaeSection}, $\Psyl$ acts trivially on $u$, and so we primarily need $H^*(\Psyl; k)$.
This result is well-known and due originally to Ravenel.

\begin{theorem}[{\cite[Theorem 3.2]{Ravenel}}]
$H^*(\Psyl; k)$ is a 6-dimensional graded vector space:
\[
H^*(\Psyl, k) \cong k\{1, h_+', h_-', g_+', g_-', h_+' g_-' = g_+' h_-'\},
\]
where $|h_\pm'| = 1$, $|g_\pm'| = 2$, and all other products of generators in positive degree are zero. In terms of Dieudonn\'e functionals, $h_+' = b$ and $h_-' = b^\phi$.%
\footnote{%
Most authors use the names $h_0$ and $h_1$ for $h_+$ and $h_-$, and either $g_0$ and $g_1$ or $b_0$ and $b_1$ for $g_+$ and $g_-$.
We adopt this alternative notation to free ourselves from notational collisions with the group element $g_1$ and the Dieudonn\'e functional $b_1$, as well as because it makes some Frobenius identities easier to memorize.
}
\end{theorem}

\begin{remark}[{\cite[Notation 5.3.3]{MJHArizona}}]
$g_\pm'$ are traditionally described as Massey products, \[g'_\pm = \langle h'_\pm, h'_\mp, h'_\pm \rangle,\] but they are also the images of $h_\pm'$ under the $p$--adic Bockstein.
Note that the trivial action of $\Psyl$ on $k$ projects from the trivial action on $\W(k) / p^2$.
The exact sequence \[0 \to k\{p\} \to \W(k) / p^2 \to k \to 0\] induces the $p$--adic Bockstein as a going-around map \[\beta_p\co H^1(\Psyl; k) \to H^2(\Psyl; k),\] computed by \[p \beta_p(f)(g_1, g_2) = f(g_1) - f(g_1 g_2) + f(g_2).\]
Explicit cochain lifts for $h_\pm$ to $\W(k)/p^2$ can thus be used to compute explicit cocycles for $g_\pm = -\beta_p h_\pm$.
\end{remark}

\section{From the $0$--line to the $1$--line}\label{ZeroLine}

The original source for these calculations is Miller--Ravenel--Wilson~\cite[Theorem 5.4.b]{MRW}.
We begin with the trivial observation \[H^0(1; E_2^* / I_2) = k[u^\pm].\]
From $g \cdot u \equiv au \pmod{I_2}$ and $p \nmid |k^\times|$, we conclude \[H^0(\S_2; E_2^* / I_2) = k[u^{\pm(1-p^2)}].\]

\subsection*{Base case: short differential}
Let's calculate the first available $\delta$:
\begin{align*}
\delta(u^{1 - p^2}) & = g \cdot u^{1 - p^2} - u^{1 - p^2} \\
& = u^{1 - p^2} \left( 1 + b^\phi u_1 - b u_1^p \right)^{1-p^2} \\
& \quad - u^{1 - p^2} + o(1+p) \\
& = u^{1 - p^2}\left(b^\phi u_1 - b u_1^p + o(1+p) \right).
\end{align*}
This motivates a flurry of notation:%
\footnote{%
If we were working with $\S_2$ rather than $\Psyl$, we would have the formula $h_- = \frac{b^\phi}{a} u^{-1 + p}$.
It is easier to sanity-check such formulae, since the power of $u$ must agree with the total character of the Dieudonn\'e components, but the clutter is overwhelming.
}
\begin{align*}
v & = u^{1-p^2} \in H^0(\Psyl; E_2^* / I_2), \\
v_1 & = u_1 u^{1-p} \in H^0(\Psyl; k[u^\pm]\{u_1 / u_1^2\}), \\
h_- & = \left(g \mapsto b^\phi u^{-1+p} \right) \in H^1(\Psyl; E_2^* / I_2).
\end{align*}
In terms of this notation, we have concluded the presence of a $v_1$--Bockstein differential \[d_1(v) = h_- v v_1.\]
In fact, for $p \nmid r$, we may further conclude \[d_1(v^r) \doteq h_- v^r v_1.\]

\begin{remark}\label{H1IsNotNull}
It is easy to check that this $1$--cocycle is non-null, and so indeed represents $h_-$.
Consider $\delta(u^{-1+p})$, which generates $B^1(\S_2; E_2^{-1+p} / I_2)$: \[\delta(u^{-1+p})(g) = g \cdot u^{-1+p} - u^{-1+p} = \frac{a^\phi - a}{a} u^{-1+p}.\]
Since this expression has no dependence on $b$, $h_-$ cannot be in its span.
\end{remark}

\subsection*{Base case: medium differential}
In order to handle $v^p$, we rely on the Frobenius.
Using $\P^0(v) = v^p$, we compute \[\delta(v^p) = u^{p - p^3}\left(b u_1^p + o(p^2) \right).\]
Defining \[h_+ = \left(g \mapsto b u^{1 - p}\right) \in H^1(\Psyl; E_2^* / I_2),\] this gives \[d_p(v^p) = h_+ v^{-1+p} v_1^p.\]
The action of $\P^0$ on $1$--cocycles is $\P^0(h_\pm) = h_{\mp} v^{\pm 1}$, i.e.,
\begin{align*}
\P^0 h_- & = h_+ v^{-1}, &
\P^0 h_+ & = h_- v.
\end{align*}

\subsection*{Elastic differentials}
New complexity arises when considering $v^{p^2}$.
Applying $\P^0$ again yields \[\delta(v^{p^2}) = u^{p^2 - p^4}\left(b^\phi u_1^{p^2} + o(p^3) \right),\] or \[d_{p^2}(v^{p^2}) = \frac{h_-}{v^{-1 + p}} v^{p^2} v_1^{p^2}.\]
However, this class has already been hit:
\begin{align*}
\frac{h_-}{v^{-1 + p}} v^{p^2} v_1^{p^2} & = (h_- v v_1) v^{-p + p^2} v_1^{-1 + p^2} \\
& = d_1(v) v^{-p + p^2} v_1^{-1 + p^2} \tag{calculation of $d_1(v)$} \\
& = d_1((v)(v^{-p + p^2})) v_1^{-1 + p^2} \tag{Leibniz + $d_1(v^p) = 0$} \\
& = d_1(v^{1 - p + p^2} v_1^{-1 + p^2}). \tag{invarance of $v_1$}
\end{align*}
We can use this information to find a different cocycle representative which incorporates some ``destructive interference'' in this $v_1$--degree, yielding a longer Bockstein differential.
Namely, we can consider instead \[\overline{v^{p^2}} := v^{p^2} - v^{1 - p + p^2} v_1^{-1 + p^2} = v^{p^2}(1 - u_1^{-1 + p^2}),\] which has truncated differential%
\footnote{%
At this point we are required to include the second term in our formula for $g \cdot u$.
}
\begin{widetext}
\begin{align*}
\delta(\overline{v^{p^2}})
& = \delta(u^{p^2 - p^4} - u^{1 - p^4} (uu_1)^{-1 + p^2}) \\
& = u^{p^2 - p^4}\left(b^\phi u_1^{p^2} - b u_1^{p^3} + o(p^2+p^3) \right) \\
& \quad \quad - u^{p^2 - p^4} u_1^{-1+p^2} \left(1 + b^\phi u_1 - b u_1^p + o(1+p) \right) \cdot \left(1 + b u_1^p + o(2p)\right)^{-1 + p^2} + u^{p^2 - p^4} u_1^{-1+p^2} \\
& = u^{p^2 - p^4}\left( b^\phi u_1^{p^2} + u_1^{-1+p^2} - \left(1 + b^\phi u_1 - b u_1^p \right) \cdot \left(u_1^{-1 + p^2} - u_1^{-1 + p + p^2} b \right) + o(p+p^2) \right) \\
& = u^{p^2 - p^4} \left(b^\phi u_1^{p^2} + u_1^{-1+p^2} - \left( u_1^{-1 + p^2} + b^\phi u_1^{p^2} - 2 u_1^{-1 + p + p^2} b \right)\right) + o(p+p^2) \\
& = u^{p^2 - p^4} \left(2 b u_1^{-1 + p + p^2} + o(p+p^2)\right).
\end{align*}
\end{widetext}
After factoring, this gives \[d_{-1+p+p^2}(v^{p^2}) = 2 \frac{h_+}{v^p} v^{p^2} v_1^{-1 + p + p^2},\] or, generally for $p \nmid r$, \[d_{-1+p+p^2}(v^{rp^2}) \doteq \frac{h_+}{v^p} v^{rp^2} v_1^{-1 + p + p^2}.\]

\begin{remark}
While we're here, let's re-do the key part of the calculation using the cochain-level Leibniz law:
\begin{align*}
\delta v & = v(h_- v_1 - h_+ v_1^p v^{-1}) + o(1+p), \\
\delta v^p & = v^{-1+p} v_1^p h_+ + o(p^2),\\ 
\delta v^{p^2} & = \P^0 \P^0 \delta v = v^{1-p+p^2} v_1^{p^2} h_- + o(p^3),
\end{align*}
yields
\begin{align*}
\delta(v^{1 - p + p^2})
& = \delta(v) v^{-p + p^2} + v \delta v^{-p+p^2} + (\delta v) (\delta v^{-p+p^2}) \\
& = v^{1-p+p^2}(h_- v_1 - h_+ v_1^p v^{-1}) \\
& \quad \quad - v^{-p+p^2} v_1^p h_+ + o(1+p).
\end{align*}
In particular, we can see the origin of the factor of $2$.
\end{remark}

This $h_-$ cancellation trick is the pattern that continues.
Let $K_{rp^s}, L_{rp^s} \in \Z$ satisfy the recurrences
\begin{align*}
K_{rp^s} & = \begin{cases}
    rp^s & \text{when $s = 0$}, \\
    -1+rp^s & \text{when $s = 1$}, \\
    p K_{rp^{s-1}} & \text{otherwise},
\end{cases} \\
L_{rp^s} & = \begin{cases}
    1 & \text{when $s = 0$}, \\
    p & \text{when $s = 1$}, \\
    -1 + p + p L_{rp^{s-1}} & \text{otherwise}.
\end{cases}
\end{align*}
We will inductively exhibit the differential \[d_{L_{p^s}} v^{p^s} \doteq h_+ v^{K_{p^s}} v_1^{L_{p^s}},\] and the recurrence relations exactly track the net effect of our maneuvers during the induction.
Suppose $s \ge 2$ and that $\overline{v^{p^s}}$ is a cocycle representative exhibiting this differential, i.e., \[\delta \overline{v^{p^s}} \doteq h_+ v^{K_{p^s}} v_1^{L_{p^s}} + o(1 + L_{p^s}),\] so that its $\P^0$--iterate satisfies
\begin{align*}
\delta \P^0 \overline{v^{p^s}} & = \P^0 \delta \overline{v^{p^s}} \\
& \doteq h_- v^{1 + p K_{p^s}} v_1^{p L_{p^s}} + o(p + p L_{p^s}) \\
& = h_- v^{1+K_{p^{s+1}}} v_1^{1-p+L_{rp^{s+1}}} + o(1 + L_{p^{s+1}}).
\end{align*}
Two remarkable things have happened: first, as noted before, we can find a separate preimage through $d_1$ for this class; and second, the cochain-level differential enjoys a certain sparseness, being clear of terms for several $u_1$--degrees beyond its target.
Now, as before, we use the separate lift \[d_1 v^{1 + K_{p^{s+1}}} v_1^{-p + L_{p^{s+1}}} \doteq h_- v^{1 + K_{p^{s+1}}} v_1^{1 - p + L_{p^{s+1}}},\] record the difference of cochains as \[\overline{v^{p^{s+1}}} = \P^0 \overline{v^{p^s}} - k v^{1 + K_{p^{s+1}}} v_1^{-p + L_{p^{s+1}}}\] (where $k$ is the coefficient making ``$\doteq$'' true), and calculate its differential using cochain-level Leibniz as
\begin{align*}
\delta \overline{v^{p^{s+1}}}
& = \delta(\P^0 \overline{v^{p^s}}) \\
& \quad - v_1^{-p + L_{p^{s+1}}} \left(\delta v \cdot v^{K_{p^{s+1}}} \right. \\
& \quad \quad \left. + v \cdot \delta v^{K_{p^{s+1}}} + (\delta v)(\delta v^{K_{p^{s+1}}})\right) \\
& = h_- v^{1+K_{p^{s+1}}} v_1^{1-p+L_{rp^{s+1}}} + o(1 + L_{p^{s+1}}) \\
& \quad - v_1^{-p + L_{p^{s+1}}} (v \left(h_- v_1 - h_+ v^{-1} v_1^p\right) \cdot v^{K_{p^{s+1}}} \\
& \quad \quad + o(1+p)) \\
& = h_+ v^{K_{p^{s+1}}} v_1^{L_{p^{s+1}}} + o(1 + L_{p^{s+1}}).
\end{align*}
Note that, in resolving the application of the Leibniz rule, we finally made use of the higher terms which we had previously calculated in $\delta v$.
Finally, for $p \nmid r$ and $s \ge 1$, the cohomological Leibniz law entails \[d_{L_{rp^s}}(v^{rp^s}) \doteq h_+ v^{K_{rp^s}} v_1^{L_{rp^s}}.\]

\section{From the $1$--line to the $2$--line}

The original source for these next differentials is Shimomura--Tamura~\cite[Equations (3.4.1--4), Lemma 3.6]{ShimomuraTamura}.
To continue our analysis, let us first tabulate the differentials calculated so far:
\[
d(v^{rp^s}) \doteq
\begin{cases}
h_- v^r v_1 & \text{when $s = 0$}, \\
h_+ v^{-p^{s-1} + rp^s} v_1^{-1 + p^{s-1} + p^s} & \text{when $s \ge 1$}.
\end{cases}
\]
The classes $h_- v^{r p^s}$ which have been hit are those with $s = 0$, hence the ones still surviving are those with $s \ge 1$.
The classes $h_+ v^{r p^s}$ which have been hit are those for which $r = -1+r'p$ where $p \nmid r'$, hence the ones still surviving are those with $r \equiv -1 \pmod{p^2}$ or with $r \not\equiv -1 \pmod{p}$.
We proceed similarly to the previous section: we will use the Frobenius to drive an induction, based on some short differentials with explicit cocycle representatives of slightly higher $u_1$--degree than is strictly needed for their own purposes.

\subsection*{The $h_-$ family}
A good first pass for $v^p h_-$ is given by%
\footnote{%
We guessed this $\tlog$ after blind computations in the cobar complex---actually before we found the one in $g \cdot u$.
}%
\footnote{%
The attentive reader will note that we have divided by $v_1$ in this expression.
Since $\tlog(a x)$ is divisible by $a$ and since the Lubin--Tate ring (even modulo $p$) is a domain, this determines a unique element.
We are even permitted to perform calculations with the action extended over the field of fractions, though this is rarely practical.
}
$v^p v_1^{-1} \tlog(v_1 h_-) \equiv v^p h_- \pmod{u_1},$
with truncated differential
\begin{widetext}
\begin{align*}
\delta\left( \frac{v^p}{v_1} \tlog(v_1 h_-) \right)(g_1, g_2)
& = \frac{v^p}{v_1} \left( \tlog\left(b_1^\phi u_1 \right) - \tlog\left((b_1^\phi + b_2^\phi) u_1 \right) \right) + g_1 \cdot \left(\frac{v^p}{v_1} \tlog\left(b_2^\phi u_1 \right) \right) \\
& = \frac{v^p}{v_1} \left( \tlog\left(b_1^\phi u_1 \right) - \tlog\left((b_1^\phi + b_2^\phi) u_1 \right) + \tlog\left(\frac{u_1 (1 + b_1 u_1^p) b_2^\phi}{1 + b_1^\phi u_1 - b_1 u_1^p + (c_1 - c_1^\phi) u_1^{1+p}} \right) \right. \\
& \quad \quad + b_1 b_2^\phi u_1^{1+p} - b_1^\phi b_1 b_2^\phi u_1^{2+p} - \frac{1}{2} b_1 (b_2^\phi)^2 u_1^{2+p} + o(3+p) \Bigg) \\
& = \frac{v^p}{v_1} \left(
C^p(b_1^\phi, b_2^\phi) u_1^p
+ 2 b_1 b_2^\phi u_1^{1+p}
- 2 (b_1 b_1^\phi b_2^\phi + b_1 b_2^\phi b_2^\phi + b_2^\phi c_1) u_1^{2+p}
+ o(3+p) \right).
\end{align*}
\end{widetext} \noindent
Based on this, we set
\begin{align*}
g_+ & := \left((g_1, g_2) \mapsto C^p\left(b_1^\phi, b_2^\phi \right) u^{1-p} \right) \\
& \in H^2(\Psyl; E_2^* / I_2),
\end{align*}
in terms of which we then write \[d_{-1+p}(v^p h_-) = g_+ v^{-1+p} v_1^{-1+p}.\]
For $v^{rp^s} h_-$, $s \ge 1$ and generic $r$, the calculation $d_{-1+p} v^{np} = 0$ from the previous section couples to the cohomology Leibniz rule to give
\begin{align*}
d_{-1+p}(h_- v^{rp^s}) & = d_{-1+p}(v^{-p + rp^s} h_- v^p) \\
& = d_{-1+p}(h_- v^p) v^{-p + rp^s} \tag{$d_{-1+p}(v^p) = 0$}  \\
& = (g_+ v^{-1+p} v_1^{-1+p}) \cdot v^{-p + rp^s} \tag{previous case} \\
& = g_+ v^{-1 + rp^s} v_1^{-1+p}.
\end{align*}\
This gives the \emph{entire} $h_-$ family, without induction.

We will soon need a cocycle whose next two $v_1$--degrees under $\delta$ we also understand.
We couple the calculation above to the Leibniz rule to check that
\begin{align*}
\overline{h_- v^{rp}} & := v^{rp} \bigg(v_1^{-1} \tlog(v_1 h_-) + v^{-1} \bigg( \\
& \quad \quad v_1^p (r+1) c \\
& \quad \quad + u^{-1+p} v_1^{1+p} \bigg(-\frac{r-1}{2} d^\phi - \frac{r+3}{2} b^\phi c \bigg) \\
& \quad \bigg) \bigg) + o(2+p)
\end{align*}
has differential
\begin{align*}
\delta \overline{h_- v^{rp}} & = g_+ v_1^{-1+p} v^{-1+rp} - \frac{r-1}{2} g_- v_1^{1+p} v^{-1+rp} \\
& \quad \quad + o(2+p).
\end{align*}

\begin{remark}
If we were satisfied to work with the sharper truncation $o(p)$, the calculation becomes a fair bit more pleasant.
\begin{align*}
& \delta\left( \overline{v^p h_-} \right)(g_1, g_2) = \frac{v^p}{v_1} \Bigg( \\
& \quad \quad \tlog\left(b_1^\phi u_1 \Gmminus (b_1^\phi + b_2^\phi) u_1 \Gmplus b_2^\phi \cdot \frac{u_1}{1 + b^\phi_1 u_1} \right) \\
& \quad \quad + C^p\left(b_1^\phi u_1, \Gmminus (b_1^\phi + b_2^\phi) u_1, b_2^\phi \cdot \frac{u_1}{1 + b^\phi_1 u_1}\right) \\
& \quad \quad + o(1+p) \Bigg).
\end{align*}
We claim that the first summand vanishes, hence that the second part determines the $u_1$--Bockstein differential.
To see this, apply the $\widehat \G_m$--group law:
\begin{align*}
& b_1^\phi u_1 \Gmminus (b_1^\phi + b_2^\phi) u_1 \Gmplus b_2^\phi \cdot \frac{u_1}{1 + b^\phi_1 u_1} \\
& = -1 + \frac{\left(1 + b_1^\phi u_1 \right) \left( 1 + b_2^\phi \cdot \frac{u_1}{1 + b^\phi_1 u_1} \right)}{1 + (b_1^\phi + b_2^\phi) u_1} \\
& = -1 + \frac{\left(1 + b_1^\phi u_1 \right) \left( \left( 1 + b^\phi_1 u_1 \right) + b_2^\phi u_1 \right)}{\left(1 + (b_1^\phi + b_2^\phi) u_1\right) \left( 1 + b^\phi_1 u_1 \right)} = 0,
\end{align*}
and $\tlog(0) = 0$.
Up to higher-order terms, we have
\begin{align*}
& C^p\left(b_1^\phi u_1, \Gmminus (b_1^\phi + b_2^\phi) u_1, b_2^\phi \cdot \frac{u_1}{1 + b^\phi_1 u_1}\right) \\
& = C^p\left(b_1^\phi, - (b_1^\phi + b_2^\phi), b_2^\phi \right) u_1^p + o(1+p) \\
& = C^p\left(b_1^\phi, b_2^\phi \right) u_1^p + o(1+p).
\end{align*}
\end{remark}

\subsection*{Base case: short differential on $h_+$}
Let us begin our investigation of $h_+ v^{rp^s}$ with $r \not\equiv -1 \pmod{p}$ and $s = 0$.
Calculating with a naive lift yields \[\delta(h_+ v^r)(g_1, g_2) = v^r u^{1-p} (1+r) b_1^\phi b_2 u_1 + o(2).\]
Recognizing the Dieudonn\'e functionals, we choose the partially corrected cocycle%
\footnote{%
$b^\varphi c^\varphi - d^\varphi$ cobounds $C^p(b_1, b_2)$ with $c_1^\phi b_2^\phi + b_1^\phi c_2$.
We advise thinking of these as infinitary and finitary forms of $g_-$.
}
\begin{align*}
\overline{h_+ v^r} & := h_+ v^r + (1+r) v_1 v^r c^\phi \\
& \quad + \binom{1+r}{2} v_1^2 v^r (b^\phi c^\phi - d^\phi) u^{-1+p},
\end{align*}
which gives \[\delta(\overline{h_+ v^r}) = -\binom{1 + r}{2} v^r v_1^2 C^p(b_1, b_2) u^{-1 + p} + o(3).\]
We thus obtain
\[
d_2(\overline{h_+ v^r}) \doteq g_- v^r v_1^2.
\]
Since $r \not \equiv -1\pmod{p}$ and $r$ is not divisible by $p$, the binomial coefficient is nonzero.

For $r$ of the special form $r = 1 - p + k p^2$, we will eventually also need this cobar differential out $o(4+p)$, which we preemptively handle now.
We use the modified representative:
\begin{align*}
\overline{h_+ v^{1-p+kp^2}}
& := v^r u^{1-p} \Big((b + 2 c^\phi u_1) (1 - 2 b u_1^p) \\
& \quad + 2 u_1^{2 + p} c^\phi (1 - c^\phi) \\
& \quad + (b^\phi c^\phi - d^\phi)(u_1^2 + u_1^{3+p})\Big).
\end{align*}
Starting from $v^r u^{1-p} = u^2 u^{-2p} u^{p^2(\cdots)}$, the first factor contributes a $2 b_1 u_1$ to the differential, and we use $2c^\phi u_1$ as a cobounder for $2 b_1^\phi b_2 u_1$ as in the first factor of the modified cocycle.
The second factor contributes $2 b_1 u_1^p$, and we use $2 b^2 u_1^p$ as a cobounder for $2 b_1 b_2 u_1^p$.
The second summand modifies the cocycle representative to its infinitary expression $C^p(b_1, b_2)$.
One then calculates directly that everything else cancels neatly, so that overall this yields \[\delta(\overline{h_+ v^{1 - p + k p^2}}) = - v^r (v_1^2 g_- + v^{-1} v_1^{3+p} g_-) + o(4+p).\]

\subsection*{Base case: medium differential on $h_+$}

A representative for the next member of the family, $v^{rp} h_+$, is given by
\begin{widetext}
\begin{align*}
\overline{v^{rp} h_+} & = \Bigg(b + c^\phi u_1 + \frac{r-2}{2} b^2 u_1^p
+ \left(\frac{r+2}{2} d + \frac{r-2}{2} b c^\phi \right) u_1^{1+p}
\\ & \quad \quad
- \frac{r+2}{2} u_1 \tlog(u_1 b^\phi) + \bigg(c^\phi - \frac{(r+2)(r+1)}{2} c\bigg) u_1^{2+p}
\\ & \quad \quad
+ \left(\frac{(r+1)r}{4} d^\phi - \frac{1}{2} b^\phi c^\phi + \frac{(r+2)(r+3)}{4} b^\phi c \right)u_1^{3+p} \Bigg) u^{1-p} v^{rp}.
\end{align*}
\end{widetext}

\noindent
This is painstakingly won by repeated application of the following few tricks:

\begin{itemize}
\item
For any $x b_1 c_2 + y c_1 b_2$, we can use $\delta\left(\frac{y - x}{2} d\right)$ to rewrite the original sum into $z (b_1 c_2 + c_1 b_2)$, where $z = \frac{x + y}{2}$, at the cost of introducing some extraneous terms.
\item
We can delete any balanced term $z(b_1 c_2 + c_1 b_2)$ by adding $\delta(z b c)$.
\item
The $v_1^{1+p} C^p(b_1^\phi, b_2^\phi)$ term introduced by $\delta d$ is sufficiently $v_1$--divisible that it can be canceled with $v_1^2 \delta \overline{v^p h_-}$.
\end{itemize}

\noindent
Otherwise, one straightforwardly applies the Leibniz rule to terms like $\delta(b^N c^M)$ to ultimately calculate \[d_{3+p}(\overline{v^{rp} h_+}) = \frac{r(r+1)}{4} g_- v_1^{3+p} v^{-1+rp}.\]

\begin{remark}
Skipping ahead, it is tempting to try to resolve this differential similarly to the elastic case, using $\delta v^{1+p}$ as a cobounder for $v_1 h_- v^{1+p}$ and $v_1^p h_+ v^p$.
However, the $v_1^p h_+ v^p$ contributed by $\delta v$ cancels with the $v_1^p$--contribution from $\P^0 \delta v$, preventing us from using that trick until the $p$ digit of $r$ clears.
\end{remark}

\subsection*{Base case: long differential on $h_+$}

Lastly, we consider $h_+ v^{-1+kp^2}$.
The calculation of the differential on this class has most of the features of the inductive case; as such, it will be relatively short compared to the previous base case calculations.
We have the identity $h_+ v^{-1+kp^2} = \P^0 h_- v^{kp}$, hence $\P^0 \overline{h_- v^{kp}}$ gives a candidate cochain lift with associated differential
\begin{align*}
\delta \P^0 \overline{h_- v^{kp}}
& = \P^0 \delta \overline{h_- v^{kp}} \\
& = g_- v_1^{-p+p^2} v^{1-p+kp^2} + o(2 + p^2).
\end{align*}
The leading $v_1^{-p+p^2}$ term has already been hit by $d_2\left(-\overline{v^{1-p+kp^2} h_+} v_1^{-2-p+p^2}\right)$, which we use to modify our representative for $h_+ v^{-1+kp^2}$:
\begin{align*}
\overline{h_+ v^{-1+kp^2}} & = \P^0 \overline{h_- v^{kp}} + v_1^{-2-p+p^2} \overline{v^{1-p+kp^2} h_+}, \\
\delta \overline{h_+ v^{-1+kp^2}} & = - v_1^{1+p^2} v^{- p + kp^2} g_- + o(2+p^2).
\end{align*}

\subsection*{Elastic differentials on $h_+$}

Now that we've covered a set of base cases at low values of $s$, we take $m = rp^s$ not covered above and seek an induction to cover the remainder.
We cannot directly apply our $\P^0$ engine, as it now also acts nontrivially on the \emph{source}, where it introduces shifts by $v$ and $v^{-1}$ which disturb the modular conditions we set on $r$.
The new trick is that, just as we can extend differentials through targets already hit, we can also move their sources by using differentials from the previous line.
Specifically, we can use the cochain Leibniz rule to calculate
\begin{align*}
\delta(v^{1 + rp^{s+1}})
& = h_- v^{1 + rp^{s+1}} v_1 \\
& \quad \quad - (1 - rp^s) h_+ v^{rp^{s+1}} v_1^p + \lambda_{1+rp^{s+1}},
\end{align*}
where $\lambda_{1+rp^{s+1}}$ is some $u_1^{1+p}$--divisible cochain.
Rearranging and applying $\delta$ again, we have
\begin{align*}
& \hspace{-2em} \delta((1 - rp^s) h_+ v^{rp^{s+1}} v_1^p - \lambda_{1+rp^{s+1}}) \\
& = -\delta \delta(v^{1+rp^{+1}}) + \delta(h_- v^{1+rp^{s+1}} v_1) \\
& = v_1 \P^0 \delta (h_+ v^{rp^s}).
\end{align*}
In fact, we see that if we prefer some corrected class \[\overline{h_+ v^{rp^s}} = h_+ v^{rp^s} + v_1 (h_+ v^{rp^s})',\] we could absorb that correction into \[\overline{\lambda_{1+rp^{s+1}}} = \lambda_{1+rp^{s+1}} + v_1^{1+p} \P^0(h_+ v^{rp^s})',\] giving altogether a first pass at the next corrected class in the intended family:
\begin{align*}
& \hspace{-1em} \delta((1 - rp^s) h_+ v^{rp^{s+1}} - v_1^{-p} \overline{\lambda_{1+rp^{s+1}}}) \\
& = v_1^{1-p} \P^0 \delta(\overline{h_+ v^{rp^s}}).
\end{align*}

Let $M_{rp^s}, N_{rp^s} \in \Z$ be the recurrences determined by
\begin{align*}
M_{rp^s} & = \begin{cases}
    rp^s & r \not\equiv -1 \pmod p,\,s = 0, \\
    -1 + rp^s & r \not\equiv -1 \pmod p,\,s = 1, \\
    1 - p + rp^s & r \equiv -1 \pmod{p^2},\,s = 0, \\
    -1 + p M_{rp^{s-1}} & \text{otherwise};
\end{cases} \\
N_{rp^s} & = \begin{cases}
    2 & r \not\equiv -1 \pmod p,\,s = 0, \\
    3 + p & r \not\equiv -1 \pmod p,\,s = 1, \\
    1 + p^2 & r \equiv -1 \pmod{p^2},\,s = 0, \\
    3 - p + p N_{rp^{s-1}} & \text{otherwise}.
\end{cases}
\end{align*}
We claim the inductive differential \[d_{N_{rp^s}} h_+ v^{rp^s} \doteq g_- v^{M_{rp^s}} v_1^{N_{rp^s}}.\]
To this end, let $\overline{h_+ v^{rp^s}}$ be a cochain witnessing such a differential.
The procedure described above shows
\begin{align*}
& \hspace{-1em} \delta(v_1^p (1-rp^s) v^{rp^{s+1}} h_+ - \overline{\lambda_{1+rp^{s+1}}}) \\
& = v_1 \P^0 (g_- v^{M_{rp^s}} v_1^{N_{rp^s}} + o(1 + N_{rp^s})) \\
& = g_+ v^{-1 + p M_{rp^s}} v_1^{1 + p N_{rp^s}} + o(1 + p + pN_{rp^s}).
\end{align*}
This leading class was already a target of the $h_-$ family: \[d_{-1+p}(h_- v^{p M_{rp^s}} v_1^{2 - p + p N_{rp^s}}) = g_+ v^{-1 + p M_{rp^s}} v_1^{1 + p N_{rp^s}}.\]
Using the sparse cochain lifts from earlier, setting
\begin{align*}
\overline{h_+ v^{rp^{s+1}}} & = h_+ v^{rp^{s+1}} - (1-rp^s)^{-1} \lambda_{1+rp^{s+1}} v_1^{-p} \\
& \quad \quad - (1-rp^s)^{-1} \overline{h_- v^{p M_{rp^s}}} v_1^{2 - 2p + p N_{rp^s}}
\end{align*}
gives
\begin{align*}
\delta \overline{h_+ v^{rp^{s+1}}} v_1^p & \doteq g_- v^{-1 + p M_{rp^s}} v_1^{3 + p N_{rp^s}} \\
& \quad \quad + o(4 + p N_{rp^s}).
\end{align*}

\section{From the $2$--line to the $3$--line}\label{FromTwoToThree}

The original source for these differentials is Shimomura~\cite[Proposition 3.7]{Shimomura}.
Tracing through the differentials off of the $1$--line, the untouched classes on the $2$--line are $g_+ v^n$ with $n \not\equiv -1 \pmod p$, as well as $g_- v^{-1 - p - \cdots - p^{s-2} + r'p^{s'}}$ with $s' \ge 1$, $r' \not\equiv -1 \pmod p$.
Recognizing the $p$--adic expansion \[(p - 1)^{-1} = -1 - p - p^2 - \cdots,\] we write an index $m$ as \[(p - 1)^{-1} - m = R p^S\] for $R$ a $p$--adic unit and $S \ge 0$ an integer exponent.%
\footnote{%
This choice of $S$ is off by $1$ from other authors' accounts.
}
(See \Cref{DualityDiscussion} for ``why'' $R$ and $S$ appear.)
The surviving $g_- v^m$ terms are thus those satisfying all three of $R \equiv -1 \pmod p$, $R \not\equiv -1 \pmod{p^2}$, and $S \ge 0$.

\begin{remark}
Where we have previously had to deal with some ambiguity in our choice of finitary and infinitary forms of $g_+$, \[g_+ = C^p(b_1^\phi, b_2^\phi) u^{1-p} \sim (c_1 b_2 + b_1 c_2^\phi) u^{1-p},\] we have a new ambiguity on the $3$--line:%
\footnote{%
The center relation comes from expanding $\delta \delta e = 0$, where $e$ is the next Dieudonn\'e functional.
}
\[h_- g_+ \overset{h_- \smile_1 g_+}{\sim} g_+ h_- \overset{C^p(c_1^\varphi, c_2^\varphi, b_1^\varphi b_2)}{\sim} h_+ g_- \overset{h_+ \smile_1 g_-}{\sim} g_- h_+.\]
Since we're manipulating cochains, we need to name which representative we're using, which accounts for some of the verbosity in this section.
\end{remark}

\subsection*{Base case: short differential on $g_+$}

We reassocate and apply the Leibniz rule to $g_+ v^m$:
\begin{align*}
\delta(g_+ v^n)
& = \delta(u^{1+m-p-mp^2} C^p(b_1^\phi, b_2^\phi)) \\
& = (1+m) (h_- v_1 + o(2)) u^{1+m-p-mp^2} \\
& \quad \quad \quad \cdot C^p(b_2^\phi, b_3^\phi) \\
& \doteq (h_- g_+) v^m v_1 + o(2),
\end{align*}
provided $m \not\equiv -1 \mod p$.

We will also need the cochain differential out to higher order on the specific classes $g_+ v^{-p+kp^2}$.
First, note the naive lift is already fairly sparse: writing
\begin{align*}
& \hspace{-1em} \delta \overline{g_+ v^{-p+kp^2}} \\
& = v^{-p+kp^2} \Bigg(h_- g_+ v_1 + \sum_{j=2}^{2+p} \omega_j v_1^j + o(3+p)\Bigg),
\end{align*}
for cochains $\omega_j \in C^3(\Psyl; k[u^\pm])$ (i.e., without $v_1$--contributions of their own), we have $\omega_{< p} = 0$.

To analyze $\omega_{\ge p}$, consider the iterated differential
\begin{align*}
0 & = \delta \delta \overline{g_+ v^{-p+kp^2}} \\
& = \delta(h_- g_+ v^{-p+kp^2}) v_1 + \delta(v^{-p+kp^2} \omega_p) v_1^p \\
& \quad \quad + \delta(v^{-p+kp^2} \omega_{1+p}) v_1^{1+p} + \delta(v^{-p+kp^2} \omega_{2+p}) v_1^{2+p} \\
& \quad \quad + o(3+p).
\end{align*}
The first term contributes \[\delta(v^{-p+kp^2} h_- g_+) = v^{-p+kp^2}(h_+ h_- g_+ u_1^p + o(2p)),\] from which it follows that $\delta(v^{-p+kp^2} \omega_p) v_1^p = o(1+p)$, i.e., $\omega_p$ is a cocycle.
Because $H^*(\S_2^1; k[u^\pm])$ vanishes in this internal degree, we know we can modify $\overline{g_+ v^{-p+kp^2}}$ by a suitable correction $\sigma_p$: \[\delta(v^{-p+kp^2} \sigma_p v_1^p) = v^{-p+kp^2}(-\omega_p v_1^p + h_- \sigma_p v_1^{1+p} + o(2p)).\]
The $v_1^{1+p}$--term of the iterated differential becomes
\begin{align*}
& \delta(v^{-p+kp^2} (h_- \sigma_p + \omega_{1+p})) = \\
& \quad \quad v^{-p+kp^2} (h_+ h_- g_+ v^{-1} + o(p)).
\end{align*}
Because $h_+ h_- g_+ = \delta(c g_+)$ and because $H^*(\S_2^1; k[u^\pm])$ again vanishes in this internal degree, we know we can find some correcting term $\sigma_{1+p}$ cobounding the $v_1^{1+p}$--term with $c g_+$.
Since neither correction disturbs the $v_1^{2+p}$--term, we see that the double differential vanishes in that degree, so that $\omega_{2+p}$ is a cocycle, hence cobounded with some rescaling of $h_- g_+$ by a (possibly nonzero) scalar $k$.
Altogether, this gives
\begin{align*}
& \hspace{-1em} \delta\left(\overline{g_+ v^{-p+kp^2}} + v^{-p+kp^2} \sum_{j=p}^{2+p} \sigma_j v_1^j\right) \\
& = v^{-p+kp^2}(h_- g_+ v_1 - c g_+ v^{-1} v_1^{1+p} \\
& \quad \quad \quad + k h_- g_+ v^{-1} v_1^{2+p}) + o(3+p).
\end{align*}

With this in mind, consider the following cochain:
\begin{align*}
& \hspace{-1em} \overline{g_+ v^{-p + kp^2}} \\
& = v^{-p+kp^2} u^{1-p} \Big(u^{-1+p} g_+ \\
& \quad \quad + u_1^p (-3b_1 d_2 + 3 b_1 b_2 c_2 + 3 b_1^2 c_2 + b_1^3 b_2^\phi) \\
& \quad \quad + u_1^{1+p} \Big(-3(c_1^\phi(d_2 - b_2 c_2^\phi) - b_1^\phi b_2^2 c_2^\phi) \\
& \quad \quad \quad + 3(b_1^\phi b_2 + c_1^\phi)c_1^\phi b_2 + b_1^\phi(b_1^\phi - b_2^\phi) b_2^3\Big)\Big).
\end{align*}
The $u_1^p$ correction can be understood as follows:
\begin{itemize}
    \item $b_1 d_2$ converts $b_1 C^p(b_2^\varphi, b_3^\varphi)$ into its finitary form $b_1(c_2 b_3 + b_2 c_3^\varphi)$.
    \item $b_1 b_2 c_2 + b_1^2 c_2$ trades $b_1(c_2 b_3 - b_2 c_3)$ for $C^3(b_1, b_2) b_3^\varphi$ (where the Frobenius twist is inherited from $\delta c = -b_1 b_2^\varphi$).
    \item $b_1^3 b_2^\varphi$ cancels the remainder, and $\omega_p$ is cleared.
\end{itemize}
The $u_1^{1+p}$ correction is similarly glamorless, but it lets us directly verify that there is a nonzero contribution of $h_- g_+$ in degree $u_1^{2+p}$.
In the end, the precise cochain differential is
\begin{align*}
\delta \overline{g_+ v^{-p + kp^2}} & = v^{-p + kp^2} \Big(h_- g_+ v_1 - c g_+ v^{-1} v_1^{1+p} \\
& \quad \quad \quad + h_- g_+ v^{-1} v_1^{2+p}\Big) + o(3+p).
\end{align*}

\begin{remark}
The particular cochain for $\rho$ arising in this differential is a direct consequence of the term $g_1 \cdot \omega(g_2, g_3)$ in the formula for $\delta$.
\end{remark}

\subsection*{Base case: medium differential on $g_-$}

The medium differential on the $g_-$ family is given by \[d_p g_- v^{rp} = (2 + (r-1)) h_+ g_- v^{-1+rp} v_1^p.\]
The cochain witness $\overline{v^p g_-}$ is quite complex:
\begin{widetext}
\begin{align*}
\overline{v^p g_-}
& = v^p u^{-1+p} \bigg(C^p(b_1, b_2) \\
& \quad \quad + (d_2^\phi + b_2^\phi c_2)(-1 + (1 + b_1^\phi u_1)^{-1+p}) \\
& \quad \quad + 2 c_2 u_1^{-1} (-b_1^\phi u_1 + \tlog b_1^\phi u_1) \\
& \quad \quad + 2 b_1 u_1^{-2} \Big( (1 + u_1 b_1^\phi + u_1 b_2^\phi) \tlog(u_1 b_1^\phi + u_1 b_2^\phi) - (1 + u_1 b_1^\phi) \tlog(u_1 b_1^\phi) - u_1 b_2^\phi - u_1^2 (b_1^\phi b_2^\phi + 2^{-1} b_2^{2\phi}) \Big) \\
& \quad \quad + 2 u_1^{-2+p} \Big( b_1(b_2 c_2 - d_2) + b_1^2 c_2 + 3^{-1} b_1^3 b_2^\phi - b_1 b_2 + b_1 C^p(b_1^\phi, b_2^\phi) \Big) \\
& \quad \quad + u_1^{-1+p} \Big( \\
& \quad \quad \quad \quad - 2 c_1^\phi d_2 + 2 c_1 b_1 c_2^\phi - 2 (c_2 - c_1^\phi) C^p(b_1^\phi, b_2^\phi) \\
& \quad \quad \quad \quad + (c_1^2 b_2 - b_1 c_2^2 + b_1^\phi b_2^2 - b_1^2 b_2^\phi) + 2 c_2(b_1^{2+\phi} + b_1^{1+\phi} b_2 + b_1 b_2^{1 + \phi}) + (b_1^2 b_2^{1+2\phi} + 3^{-1} b_1^3 ((b_1^\phi + b_2^\phi)^2 - b_1^{2 \phi})) \\
& \quad \quad \Big) \bigg)
\end{align*}
\end{widetext}
\noindent
where we have arranged the summands firstly so that each $u_1$--division is legal and secondly by $u_1$--degree.
We understand each group in turn.

Firstly, we have the naive lift:
\begin{align*}
& \hspace{-1em} \delta(v^p u^{-1+p} C^p(b_1, b_2)) \\
& = u^{-1+2p-p^3} \Big(-1 + (1 + b_1^\phi u_1 - b u_1^p)^{-1+2p}\Big)
\\ & \quad \quad \cdot
C^p(b_2, b_3) + o(1+p) \\
& = v^p u^{-1+p} \Big(3 b_1 u_1^p - 1 + (1 + b_1^\phi u_1)^{-1}\Big)
\\ & \quad \quad \cdot
C^p(b_2, b_3) + o(1+p) \\
& = v^p u^{-1+p} \Bigg(3 b_1 C^p(b_2, b_3) u_1^p
\\ & \quad \quad
+ \sum_{j=1}^p (-b_1^\phi u_1)^j C^p(b_2, b_3)\Bigg) + o(1+p).
\end{align*}

The second term converts each appearance of $C^p(b_2, b_3)$ to a finitary form:
\begin{align*}
& \hspace{-1em} \delta(v^p u^{-1+p} (d_2^\phi + b_2^\phi c_2)(-1 + (1 + b_1^\phi u_1)^{-1+p})) \\
& = \delta\left(v^p u^{-1+p} \frac{b u_1^p - b^\phi u_1}{1 + b^\phi u_1}\right) (d_3^\phi + b_3^\phi c_3) \\
& \quad \quad - v^p u^{-1+p} (-1 + (1 + b_1^\phi u_1)^{-1+p}) \\
& \quad \quad \quad \cdot (C^p(b_2, b_3) - (2 b_2^{1+\phi} b_3 + b_2 b_3^{2 \phi} + 2 b_2^\phi c_3)) \\
& = v^p u^{-1+p} \sum_{j=1}^{-1+p} (-u_1 b_1^\phi)^j \Big(2 b_2^{1+\phi} b_3^\phi + b_2 b_3^{2\phi} \\
& \quad \quad \quad + 2 b_2^\phi c_3 - C^p(b_2, b_3)\Big) + o(1+p),
\end{align*}
where we applied the Leibniz rule for a twisted $1$--cochain cupped with a trivial $1$--cochain, and the first summand then vanishes to $o(1+p)$.

The third term trades each appearance of $c_3$ for a polynomial in $b$s.
Write $u^{-1+p} u_1^{-1} = v_1^{-1}$, pull out that invariant element, and consider $\delta(v^p b_1^\phi c_2 u_1)$ and $\delta(v^p c_2 \tlog b_1^\phi u_1)$ separately, applying Leibniz to both of them:%
\footnote{%
It's interesting that we \emph{twice} apply this trick of taking one of our sparse lifts of a cocycle and deleting its early naive component.
We don't have a good conceptual explanation of why this is a smart trick to have pulled; we found these expressions by brutal search, then after the fact organized them as best we could.
The best we can offer is that if you \emph{want} the spray of terms coming from the uncorrected cocycle, you can get equally well get them from the correction terms in the corrected cocycle, but those correction terms are $v_1$--divisible, which lets you locate the spray in divided contexts where the original cocycle is not ``legal''---but this doesn't quite capture our use here either.
}
\begin{align*}
& \hspace{-1em} \delta(v^p b_1^\phi c_2 u_1) \\
& = \delta(v^p b^\phi uu_1 u^{-1}) c_3 - v^p b_1^\phi u_1 \delta(c) \\
& = v^p \Bigg(b_1^\phi b_2 b_3^\phi u_1 + 2 b_1 b_2^\phi c_3 u_1^{1+p} \\
& \quad \quad \quad + \sum_{j=2}^p (-b_1^\phi)^{-1+j} b_2^\phi c_3 u_1^j\Bigg) + o(2+p),
\end{align*}
\begin{align*}
& \hspace{-1em} \delta(v^p c_2 \tlog b_1^\phi u_1) \\
& = \delta(v_1 \overline{h_- v^p}) c_3 - (v^p \tlog b_1^\phi u_1) \delta(c) \\
& = v^p \Bigg(C^p(b_1^\phi, b_2^\phi) c_3 u_1^p + 2 b_1 b_2^\phi c_3 u_1^{1+p} \\
& \quad \quad \quad + \sum_{j=1}^{-1+p} -\frac{(-b_1^\phi u_1)^j b_2 b_3^\phi}{j} \Bigg) + o(2+p),
\end{align*}
so that their sum becomes
\begin{align*}
& \hspace{-1em} \delta(2 v^p v_1^{-1} (-b_1^\phi u_1 + \tlog b_1^\phi u_1) c_2) \\
& = 2 v_1^{-1} \delta(v^p (\tlog b_1^\phi u_1) c_2 - v^p b_1^\phi c_2 u_1) \\
& = 2 u^{-1+p} (C^p(b_1^\phi, b_2^\phi) c_3 - b_1^{(-1+p)\phi} b_2^\phi c_3) u_1^{-1+p} \\
& \quad \quad - 2 u^{-1+p} \sum_{j=1}^{-2+p} (-b_1^\phi u_1)^j\left( b_2^\phi c_3 - \frac{b_1^\phi b_2 b_3^\phi}{1+j} \right) \\
& \quad \quad + o(1+p).
\end{align*}

We similarly pull $v_1^{-2}$ out of the fourth contribution.
The finitary part is then
\begin{align*}
& \hspace{-1em} \delta v^p u^{1-p} b_1 (u_1 b_2^\phi + u_1^2 (b_1^\phi b_2^\phi + 1/2 b_2^{2\phi})) \\
& = v^p u^{1-p} \Bigg( b_1^\phi b_2 b_3^\phi u_1^2 \\
& \quad \quad \quad - u_1^2 \sum_{j=1}^{-2+p} (-b_1^\phi u_1)^j \left(b_2^{1+\phi} b_3^\phi + \frac{1}{2} b_2 b_3^{2\phi} \right)\Bigg) \\
& \quad \quad + o(1+p), \\
\\
\end{align*}
and the infinitary part is
\begin{widetext}
\begin{align*}
& \hspace{-1em} \delta v^p u^{1-p} b_1 ((1 + u_1 b_1^\phi + u_1 b_2^\phi) \tlog(u_1 b_1^\phi + u_1 b_2^\phi) - (1 + u_1 b_1^\phi) \tlog(u_1 b_1^\phi)) \\
& = v^p u^{1-p}  b_2 \Bigg((1 + u_1 (b_1^\phi + b_2^\phi + b_3^\phi)) (\tlog(u_1 (b_1^\phi + b_2^\phi + b_3^\phi)) - \tlog(b_1^\phi u_1)) \\
& \quad \quad - (1 + u_1 (b_1^\phi + b_2^\phi)) (\tlog(u_1 (b_1^\phi + b_2^\phi)) - \tlog(b_1^\phi u_1)) \\
& \quad \quad - ((1 + u_1 (b_1^\phi + b_2^\phi + b_3^\phi)) \tlog(u_1 (b_1^\phi + b_2^\phi + b_3^\phi)) - (1 + u_1 (b_1^\phi + b_2^\phi)) \tlog(u_1 (b_1^\phi + b_2^\phi)))\Bigg) + o(p) \\
& = - v^p u^{1-p} u_1 b_2 b_3^\phi \tlog(b_1^\phi u_1) + o(p) = - v^p u^{1-p} u_1 b_2 b_3^\phi \sum_{j=1}^{-1+p} (-1)^{-1+j} \frac{(b_1^\phi u_1)^j}{j} + o(p).
\end{align*}
\end{widetext}
Reassembling the pieces, we see that the analyzed terms cancel, giving \[\delta \overline{g_- v^p} = 0 + o(-2+p).\]
The remaining finitary terms in $\overline{g_- v^p}$ are there to clean up $u_1^{-1+p}$ and to put $u_1^p$ into standard form, which is another excruciating verification not easily committed to print.

\subsection*{Elastic differentials on $g_-$}

Let us return to our generic parameters $(p - 1)^{-1} - m = Rp^S$ with $p \nmid R$ a $p$--adic unit.
Let $X_{Rp^S}, Y_{Rp^S} \in \Z$ be defined by the recurrences
\begin{align*}
X_{Rp^S} & = \begin{cases}
m - 1 & \text{when $S = 0$}, \\
-1 + pX_{Rp^{S-1}} & \text{otherwise};
\end{cases} \\
Y_{Rp^S} & = \begin{cases}
p & \text{when $S = 0$}, \\
-1 + p + pY_{Rp^{S-1}} & \text{otherwise}.
\end{cases}
\end{align*}
For $S \ge 1$, $R \equiv -1 \pmod p$, and $R \not\equiv -1 \pmod{p^2}$, we claim the differential \[d_{Y_{Rp^S}} g_- v^m \doteq h_+ g_- v^{X_{Rp^S}} v_1^{Y_{Rp^S}},\] which we further claim can be witnessed by a cochain satisfying:
\begin{align*}
\delta \overline{g_- v^m}
& \doteq h_+ g_- v^{X_{Rp^S}} v_1^{Y_{Rp^S}} \\
& \quad \quad - c^\phi g_- v^{X_{Rp^S}} v_1^{1 + Y_{Rp^S}} + o(2 + Y_{Rp^S}).
\end{align*}
(Compare with Shimomura~\cite[Lemma 3.6]{Shimomura}.)

Let $\overline{g_- v^m}$ be such a cochain witness.
$\P^0$ acts by
\begin{align*}
\delta \overline{g_+ v^{-1+pm}}
& := \P^0 \delta \overline{g_- v^m} \\
& = h_- g_+ v^{pX_{Rp^S}} v_1^{pY_{Rp^S}} \\
& \quad \quad - c g_+ v^{-1 + pX_{Rp^S}} v_1^{p + pY_{Rp^S}} \\
& \quad \quad + o(2p + pY_{Rp^S}),
\end{align*}
which inspires us to inspect the previous differential
\begin{align*}
\delta \overline{h_- v^{pm}}
& = \overline{g_+ v^{-1+pm}} v_1^{-1+p} \\
& \quad \quad - \frac{1-m}{2} g_- v^{-1+pm} v_1^{1+p} + \mu_{pm}.
\end{align*}
Our usual trick to modify the source then yields
\begin{align*}
& \hspace{-1em} \delta\left(\frac{1-m}{2} g_- v^{-1+pm} v_1^{1+p} - \mu_{pm}\right) \\
& = -\delta\delta \overline{h_- v^{pm}} + \delta \overline{g_+ v^{-1+pm}} v_1^{-1+p} \\
& = h_- g_+ v^{pX_{Rp^S}} v_1^{-1+p+pY_{Rp^S}} \\
& \quad \quad - c g_+ v^{-1 + p X_{Rp^S}} v_1^{-1+2p+pY_{Rp^S}} \\
& \quad \quad + o(-1 + 3p + pY_{Rp^S}).
\end{align*}
This is the target of a short differential:
\begin{align*}
\delta \overline{g_+ v^{pX_{Rp^S}}} & = v^{pX_{Rp^S}}\Big(h_- g_+ v_1 - c g_+ v^{-1} v_1^{1+p} \\
& \quad \quad \quad + h_- g_+ v^{-1} v_1^{2+p}\Big) + o(3+p).
\end{align*}
Stitching these all together gives
\begin{align*}
& \hspace{-1em} \delta\bigg(\frac{1-m}{2} g_- v^{-1+pm} - \mu_{pm} v_1^{-1-p} \\
& \quad \quad - \overline{g_+ v^{pX_{Rp^S}}} v_1^{-3+pY_{Rp^S}}\bigg) \\
& = h_- g_+ v^{X_{Rp^{S+1}}} v_1^{Y_{Rp^{S+1}}} + o(1 + Y_{Rp^{S+1}}),
\end{align*}
which nearly covers the case \[Rp^{S+1} = (p - 1)^{-1} - (-1 + p m).\]
It remains to show that we can take the specific cocycle representative appearing in the inductive hypothesis.

Note that both $h_- g_+$ and $h_+ g_-$ represent the same class, so we can add a cobounding witness to convert one to the other.
Then, consider $\sigma$ in
\begin{align*}
\delta(\overline{g_- v^{-1+pm}})
& = h_+ g_- v^{X_{Rp^{S+1}}} v_1^{Y_{Rp^{S+1}}} \\
& \quad \quad - \sigma_{-1+pm} v_1^{1 + Y_{Rp^{S+1}}} \\
& \quad \quad + o(2 + Y_{Rp^{S+1}});
\end{align*}
we would like to be able to take $\sigma_{-1+pm} = c^\phi g_-$.
To that end, apply $\delta$ again to find \[\delta \sigma v_1^{1 + Y_{Rp^{S+1}}} + o(2 + Y_{Rp^{S+1}}) = \delta h_+ g_- v^{X_{Rp^{S+1}}} v_1^{Y_{rp^{s+1}}}.\]
Applying Leibniz to the right-hand side gives \[\delta \rho v^{X_{Rp^{S+1}}} = v^{X_{Rp^{S+1}}} \delta(h_+ g_-) + (\delta v^{X_{Rp^{S+1}}}) h_+ g_-.\]
The differential in the first term vanishes because $h_+ g_-$ is a cocycle, but the differential in the second term contributes $b^\phi$, for a total of $\delta \sigma = -h_- h_+ g_-$.
A different lift of this cochain is $\delta(c^\phi g_-) = -h_- h_+ g_-$, and since $H^*(\S_2^1; k[u^\pm])$ vanishes in this internal degree, we know that we can pick a witness cobounding $c^\phi g_- - \sigma$.
Adding the witness to $\overline{g_-^{-1+pm}}$ gives $\sigma = c^\phi g_-$ exactly.

\begin{remark}
The preceding paragraph also applies to the medium differential $d_p g_- v^{rp}$, so that we properly ground the induction.
\end{remark}

\section{Discussion}\label{Discussion}

We achieved what we set out to: we verified that the cohomology of the representation can be extracted from a fixed truncation of the action formulas and a recursion via Frobenius, which lengthens the differentials while also permuting the participating classes in a controlled manner.
What remains to answer is:
\begin{itemize}
    \item How generic is this phenomenon?
    \item If it's not generic, is it instead so specific that these features uniquely determine it?
    \item If not that either, then what extra information is needed to pin down this cohomology ring (or the underlying representation) within the space of possible options?
\end{itemize}

To make sense of ``the space of possible options'', one can imagine varying the group (indeed, we needed access only to the first few Dieudonn\'e functionals, and so did not need ``all'' of $\G_2$) or the action (truncating the action formula is akin to acting on an abbreviated neighborhood of the special fiber of Lubin--Tate space).
Both of these could be codified as filtrations on some relevant moduli, e.g.: different truncations of the action sewn together by extensions supported on the annular neighborhoods, themselves governing the differentials in the co-filtration spectral sequence associated to the truncation quotients;%
\footnote{%
One might also hope for a compatibility between such extensions and Massey presentations like $g_\pm = \langle h_\pm, h_\mp, h_\pm \rangle$.
}
or we might filter the space of equivariant maps from the mod--$p$ Lubin--Tate representation to some arbitrary other ring-representation on $k\ps{y}$ by truncation degree on the target, which could connect back up to a geometric theory of derivations, connections, and curvature;
or perhaps it's possible to somehow the representation ``by Frobenius'' directly.

Beyond directly studying some moduli space, one would also hope that the relevant filtration induces a spectral sequence of representation cohomologies: however the filtration stratifies the Lubin--Tate representation, the cohomologies of its strata ought to assemble to the cohomology of the whole, and we might look for some structure on the differentials in that spectral sequence which select our representation (e.g., it might participate in finitely many differentials, so that there are only finitely many points for information about the representation to even enter).

In both of these pictures, the vanishing conjecture (or its cousin, the splitting conjecture) seems to be an important ingredient: if we had truncated the action more severely to $g \cdot u = u(1 + b^\phi u_1) + o(2)$, then we would have arrived at $\delta(\overline{v^{p^2}}) = o(1+p^2)$, and hence more classes which might be $v_1$--torsion-free than predicted by the conjecture.
So, it gives useful ``upward pressure'' on the amount of information required to select this particular calculation.
One idea for how to encode this specific bit of information is to invert the action of $\P^0$, which should dispel $v_1$--torsion and leave us just with the content of the conjecture.

All of these ideas are up for grabs; we've pursued none here.
The contribution of this note is some enunciation of what the ``good'' calculation even looks like, so that one can pick it out from among all the rest.

\begin{remark}
Motivated by the evident $p$--adic continuity in the indices in this calculation, there is a program of Hopkins, recorded by Strickland~\cite{Strickland}, to encode the homotopy of the $K(n)$--local sphere through something akin to an Iwasawa module.
Though conceptually attractive, attempts so far to implement this program beyond height $1$ have foundered, though there is much left for the reader to reinterpret and try again from a different angle.
For existing work see, e.g.,~\cite[Section 15.2]{HoveyStrickland} for computational evidence of the difficulties,~\cite{HahnMitchell,MaisonSalch,SalchZeta} for successes at height $1$,~\cite{SalchTJL} for a promising adjacent program at higher heights, and~\cite{Kohlhaase} for algebraic prior art.
\end{remark}

\begin{remark}[\cite{HopkinsGrossEquivariantVBs,HopkinsGrossAnnouncement}]\label{DualityDiscussion}
A remarkable feature of the pictures in \Cref{Illustrations} not readily discerned from the formulas in this note is their \emph{ambigrammicity}: the differential patterns are invariant under a half-turn rotation.
This invariance is ultimately due to Serre duality: $H^*(\S_2; E_2^* / p)$ is self-dual up to a twist which sends the $v$--exponent $m$ to the $v$--exponent $(p - 1)^{-1} - m$~\cite[Proposition 8.10]{Behrens} (whence our indexing in \Cref{FromTwoToThree}).

This has an interesting effect near degree $0$.
The class $v^0$ is the only $v_1$--torsion-free class on the $0$--line, essentially owing to the $p$--adic interpolation of the differentials on the classes $d_{L_{p^s}} v^{p^s}$, which satisfy $\lim_{s \to \infty} L_{p^s} = \infty$; and similarly there is a missing differential on $h_+ v^0$, which becomes another $v_1$--torsion-free class.
However, there are \emph{not} $v_1$--torsion-free classes visible on the $2$-- and $3$--lines, essentially because zero is not in the image of $(p - 1)^{-1} - m$ for standard integers $m$.
Zero \emph{is} in the image if $m$ is permitted to be a $p$--adic integer, and indeed in the Picard-graded cohomology of mod--$p$ Lubin--Tate space we do find $v_1$--torsion-free classes in the top half.

Another interesting observation is that the fix-up classes (in the form of the blue braces) exhibit partial ambigrammicity: the target fix-up for the $0$--line differentials corresponds to a source fix-up on a $2$--line differential, and the two source fix-ups for the $1$--line differentials correspond to target fix-ups on the $1$--line differentials.
(There is also a target fix-up for the $2$--line differential which does not appear as a source fix-up for the $0$--line differential, perhaps because there's nothing to fix up---the space of $0$--cochains is too small.)
One is led to wonder whether there is some useful cocycle-level Poincar\'e duality at play, but the cobar complex seems unamenable to such a thing, so this cannot be interpreted exactly as written.
Perhaps some combination of local duality for $k\ps{u_1}$ and a suitable theory of equivariant dualizing modules (see, e.g.,~\cite{BGHS}) would give a foothold.
\end{remark}

\begin{remark}
The vanishing conjecture has seen substantial recent activity, owing both to intricate work within homotopy theory (e.g.,~\cite{BGH}), novel algebraic models (e.g.,~\cite{KangSalch,SalchStab}), and technological developments in $p$--adic Hodge theory (e.g.,~\cite{ScholzeWeinstein,BSSW,BMRSSW}).
The reader of this outmoded note has plenty of modern material to catch up on.
\end{remark}

\begin{remark}
Almost all of the calculations in this note are quite mechanical, and they have a certain self-perpetuation: the blind calculation of the differentials on the $n$--line gives rise to classes on the $(n+1)$--line, whose differentials can then be blindly calculated, and so on.
One is led to wonder: can this calculation be made fully automatic, so that a computer algebra system could discover the entire structure of the spectral sequence on its own?
We can see that such a system would have to be carefully primed, e.g., it would be difficult for a CAS to discover $\tlog$, but it could make use of it if supplied as a primitive.
What such primitives turn up at higher height?---does $\tlog$, which is related to $\log_{\G_m}$, stem from working at co/height $1$, and is it replaced or extended in the larger setting?

\Cref{FirstFrobenius} may also gesture at the provenance of $\tlog$: $q$ satisfies the crossed homomorphism identity \[q(g_1 g_2) = q(g_1) (g_1 \cdot q(g_2)),\] and $\tlog$ imperfectly bridges this identity with the additive cocycles which make up $H^*(\G_2; E_2^* / p)$.  What partial homomorphisms are relevant at higher height?
\end{remark}

\begin{remark}
The $r$--polynomials in the differentials off of the $1$--line suggest an alternate route.
Consider $\delta v^{rp} v_1^{-1} \tlog(v_1 h_-)$: it vanishes up to $o(-1+p)$; in degree $p$ it carries $g_+$ with no coefficient dependence on $r$; it can be calculated explicitly through $o(2+p)$ for any particular value of $r$, e.g., $r = -1$; and the Leibniz rule for $v^{rp} \cdot v_1^{-1} \tlog(v_1 h_-)$ introduces a few $r$--linear output terms with known $\delta$--preimage inputs.
The $r$--parametric cocycle can then be usefully understood as the $r$--affine expression
\begin{align*}
\overline{h_- v^{rp}}
& = v^{rp} u^{-(1-p)} \Bigg(\\
& \quad \quad (u_1^{-1} \tlog(u_1 b^\phi) + u_1^{1+p}(d^\phi - b^\phi c)) \\
& \quad \quad + \frac{r+1}{2}(2u_1^p c - u_1^{1+p} (d^\phi + b^\phi c)) \Bigg),
\end{align*}
where the constant part comes from $r = -1$ and the sloped part from the Leibniz rule.

Attempting something similar with $v^{rp} h_+$, we can most easily find constant terms in low degree and affine terms in degrees above $p$ which clear everything except an $r$--affine $g_+ u_1^{1+p}$ and a constant $g_- u_1^{3+p}$.
Using the $h_-$--family to clear the first term introduces a \emph{quadratic} coefficient on $g_- u_1^{3+p}$---a surprise, since the earlier Leibniz argument would suggest quadratic terms turn up only beginning in degree $2p$, but by involving the $h_-$--family we have effectively divided by $v_1^{-1+p}$, which speeds up their appearance.
Taking this into account shows that the $r$--polynomials appearing in this range of the input need not be more than quadratic, and we can solve for the coefficients.

Without explicitly expanding any of the terms in this Remark, we can nonetheless use this logic to verify the cochain differentials in the main text by checking at a fixed set of $r$--values: one need only show that any cubic output terms generated by the quadratic inputs lie beyond the truncation range.
Once that is established, it is then fine even to use a set like $r \in \{-1, 0, 1\}$ to perform the spot checks, even though $0$ and $-1$ are excluded from the differential family.

Another outgrowth of this is the curious identity \[\Delta^2_r \overline{h_+ v^{rp}} = -v_1^2 \Delta_r \overline{h_- v^{rp}} + o(4+p),\] where $\Delta_r$ denotes finite difference in $r$.
\end{remark}

\begin{remark}
Expanding the recursion on the $0$--line yields an intriguing formula
\begin{align*}
\overline{v^{p^s}} & = v^{p^s} (1 - u_1^{-1+p^2})^{p^{s-2}} \\
& \quad \quad \quad \cdot \prod_{j=2}^{s-1} \left( 1 - 2 u_1^{(-1+p^j)(1+p)} \right)^{p^{s-1-j}} \\
& \quad \quad + o(1 + L_{p^s}).
\end{align*}
It would be very interesting to ascribe meaning to this ``Weierstrass product''.
It would also be interesting to uncover such products lurking in the other corrected classes, but the ``double differential'' trick in the later elastic families obscures our view.
\end{remark}

\bibliographystyle{alpha}
\bibliography{main}

\end{multicols}

\clearpage
\section{Illustrations}\label{Illustrations}

We now draw these differential patterns.
See also Behrens~\cite[Section 3]{Behrens} and Sadofsky~\cite{Sadofsky}.
Also see also \url{https://chromotopy.org/uploads/v1-bss.html}, where we produced interactive versions via LLM.

\begin{figure}[!htbp]
\begin{tikzpicture}[xscale=2.5]
\tikzset{class/.style={circle, fill=black, inner sep=0.5mm}};
\node[class] (a) at (0,0) {};
\node[class] (b) at (-2.5,1) {};
\node[class] (c) at (-4,1) {};
\draw[very thick] (b) -- ++(0.15,-0.15) -| (a);

\node at (-4, 1.3) {$c$};
\draw [decorate,decoration={brace,amplitude=0.20cm,mirror},cyan,very thick] (c) -- (b);

\node[class, gray] (c1) at (-3.5,0.80) {};
\node[gray] (cdots) at (-3, 0.5) {$\cdots$};
\node[gray] (cdots) at (-3, 0.80) {$\cdots$};
\node[class, gray] (cM) at (-2.5,0.80) {};
\node[gray] (cdotsM) at (-2, 0.5) {$\cdots$};
\node[gray] at (-3.5,0.45) {$c v_1$};
\node[gray] at (-2.5,0.5) {$c v_1^M$};

\node[class, gray] (a1) at (0.5,0) {};
\node[class, gray] (a2) at (1.0,0) {};
\node[class, gray] (a3) at (1.5,0) {};
\node[fill=white] (adots) at (2.0,0) {$\cdots$};
\node at (0.0, -0.45) {$a$};
\node[gray] at (0.5, -0.45) {$a v_1$};
\node[gray] at (1.0, -0.45) {$a v_1^2$};
\node[gray] at (1.5, -0.45) {$a v_1^3$};
\node[class, gray] (b1) at (-2,1) {};
\node[class, gray] (b2) at (-1.5,1) {};
\node[class, gray] (bNm) at (-0.5,1) {};
\node[class, gray] (bN) at (0,1) {};
\node[class, gray] (bN1) at (0.5,1) {};
\node[class, gray] (bN2) at (1,1) {};
\node[class, gray] (bN3) at (1.5,1) {};
\node at (-2.5, 1.3) {$b$};
\node[gray] at (-2.0, 1.3) {$b v_1$};
\node[gray] at (-1.5, 1.3) {$b v_1^2$};
\node[gray] at (-0.5, 1.3) {$b v_1^{N-1}$};
\node[gray] at (0, 1.3) {$b v_1^N$};
\node[gray] at (0.5, 1.3) {$b v_1^{N+1}$};
\node[gray] at (1, 1.3) {$b v_1^{N+2}$};
\node[gray] at (1.5, 1.3) {$b v_1^{N+3}$};

\draw[->, gray] (a) to[bend right=25] (bN);
\node[gray] at (0.25, 0.5) {$d_N$};
\draw[->, gray] (a1) to[bend right=25] (bN1);
\node[gray] at (0.75, 0.5) {$d_N$};
\draw[->, gray] (a2) to[bend right=25] (bN2);
\node[gray] at (1.25, 0.5) {$d_N$};
\draw[->, gray] (a3) to[bend right=25] (bN3);
\node[gray] at (1.75, 0.5) {$d_N$};

\draw[gray] (b) -- (b1);
\draw[gray] (b1) -- (b2);
\draw[gray] (b2) -- (bNm);
\draw[gray] (bNm) -- (bN);
\draw[gray] (bN) -- (bN1);
\draw[gray] (bN1) -- (bN2);
\draw[gray] (bN2) -- (bN3);
\draw[gray] (a) -- (a1);
\draw[gray] (a1) -- (a2);
\draw[gray] (a2) -- (a3);
\draw[gray] (a3) -- (adots);
\draw[gray] (c) -- (c1);
\draw[gray] (c1) -- (cdots);
\draw[gray] (cdots) -- (cM);

\node[fill=white] (bdots) at (-1.0,0.935) {$\cdots$};
\node[fill=white] (bNdots) at (2.0,1.0) {$\cdots$};

\draw[gray] (bN3) -- (bNdots);

\end{tikzpicture}
\caption{%
An illustration of the ``hook'' shorthand used in subsequent Figures for the equation $\delta a = b v_1^N + c v_1^{N+M} + o(1+N+M)$.
Each black class produces a rightward-extending family of $v_1$--multiples, where a gray bar indicates $v_1$--multiplication.
$v_1$--linearity induces a ``ladder'' pattern, originating at a $v_1$--indivisible class.
The vertical part of the hook indicates this first differential, and the horizontal part indicates the surviving part of the $b$--family.
If present, the blue brace indicates the next part of the \emph{cochain} differential.
}
\label{HookLegend}
\end{figure}
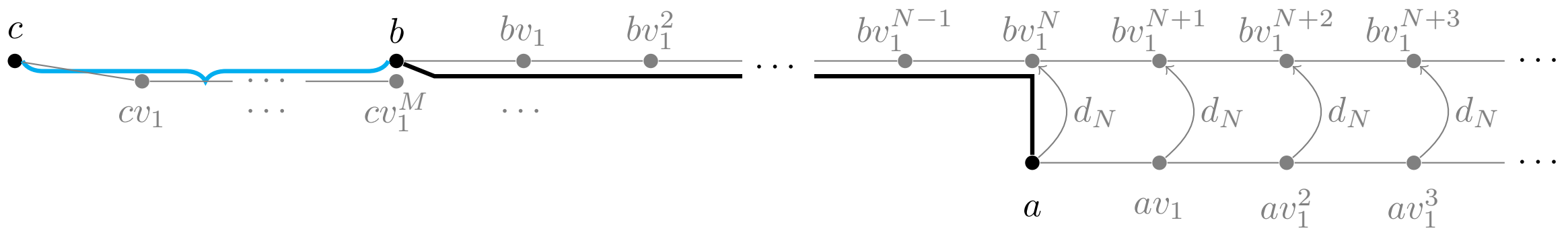

\begin{figure}[!htbp]
\begin{tikzpicture}[xscale=1.3]
\tikzset{class/.style={circle, fill=black, inner sep=0.5mm}};
\node at (-4, 1.5) {$\cdots$};
\node at (7, 1.5) {$\cdots$};
\begin{scope}[xshift=-2.5cm]
\node[class] (v0) at (0,0) {};
\node at (0.35, 0.1) {$v^{-1}$};
\node[class] (v0hp) at (0.5,1) {};
\node at (1.0, 1.1) {$h_+ v^{-1}$};
\node[class] (v0hm) at (-0.5,1) {};
\node at (-0.0, 1.1) {$h_- v^{-1}$};
\node[class] (v0gp) at (0.5,2) {};
\node at (1.0, 2.1) {$g_+ v^{-1}$};
\node[class] (v0gm) at (-0.5,2) {};
\node at (-0.0, 2.1) {$g_- v^{-1}$};
\node[class] (v0r) at (0,3) {};
\node at (0.4, 3.1) {$\rho v^{-1}$};
\end{scope}
\node[class] (v0) at (0,0) {};
\node at (0.25, 0.1) {$1$};
\node[class] (v0hp) at (0.5,1) {};
\node at (0.8, 1.1) {$h_+$};
\node[class] (v0hm) at (-0.5,1) {};
\node at (-0.2, 1.1) {$h_-$};
\node[class] (v0gp) at (0.5,2) {};
\node at (0.8, 2.1) {$g_+$};
\node[class] (v0gm) at (-0.5,2) {};
\node at (-0.2, 2.1) {$g_-$};
\node[class] (v0r) at (0,3) {};
\node at (0.25, 3.1) {$\rho$};
\begin{scope}[xshift=2.5cm]
\node[class] (v0) at (0,0) {};
\node at (0.25, 0.1) {$v$};
\node[class] (v0hp) at (0.5,1) {};
\node at (0.9, 1.1) {$h_+ v$};
\node[class] (v0hm) at (-0.5,1) {};
\node at (-0.1, 1.1) {$h_- v$};
\node[class] (v0gp) at (0.5,2) {};
\node at (0.9, 2.1) {$g_+ v$};
\node[class] (v0gm) at (-0.5,2) {};
\node at (-0.1, 2.1) {$g_- v$};
\node[class] (v0r) at (0,3) {};
\node at (0.35, 3.1) {$\rho v$};
\end{scope}
\begin{scope}[xshift=5cm]
\node[class] (v0) at (0,0) {};
\node at (0.3, 0.1) {$v^2$};
\node[class] (v0hp) at (0.5,1) {};
\node at (0.95, 1.1) {$h_+ v^2$};
\node[class] (v0hm) at (-0.5,1) {};
\node at (-0.05, 1.1) {$h_- v^2$};
\node[class] (v0gp) at (0.5,2) {};
\node at (0.95, 2.1) {$g_+ v^2$};
\node[class] (v0gm) at (-0.5,2) {};
\node at (-0.05, 2.1) {$g_- v^2$};
\node[class] (v0r) at (0,3) {};
\node at (0.4, 3.1) {$\rho v^2$};
\end{scope}
\end{tikzpicture}
\caption{%
Illustration of $H^*(\S_2^1; k[u^\pm])$.
Cohomological degree is drawn vertically and topological degree horizontally.
The figure extends indefinitely to the left and to the right.
$\rho$ is shorthand for the top class, where we generally take the representative $h_+ g_-$.
}
\label{CohomologyAtK}
\end{figure}
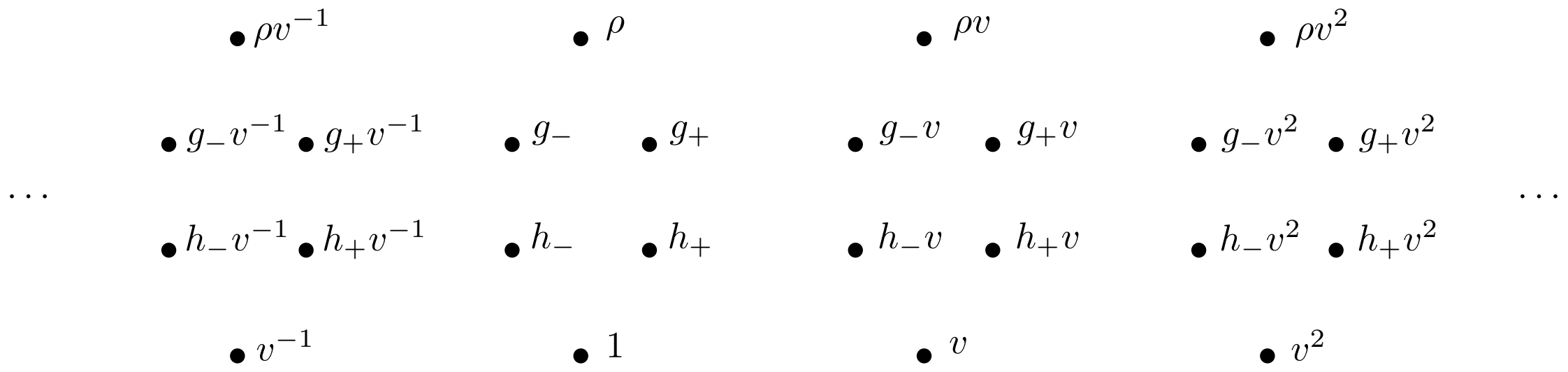

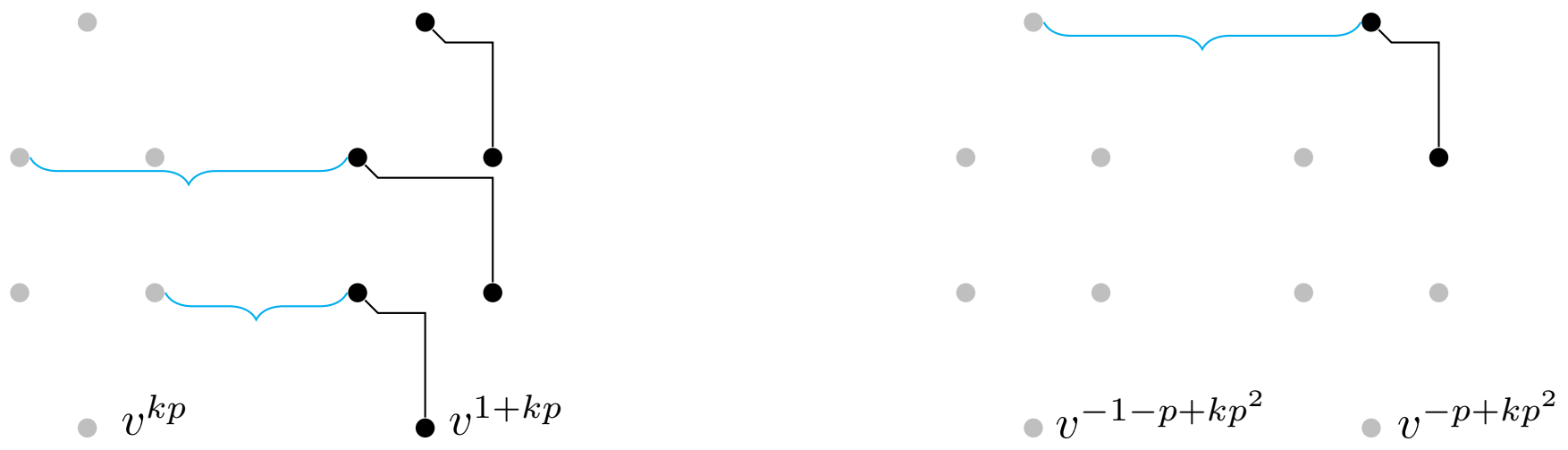
\begin{figure}[!htbp]
\begin{tikzpicture}
\tikzset{class/.style={circle, fill=black, inner sep=0.5mm}};
\node[class] (v1) at (0,0) {};
\node at (0.6, 0.1) {$v^{1+kp}$};
\node[class] (v1hp) at (0.5,1) {};
\node[class] (v1hm) at (-0.5,1) {};
\node[class] (v1gp) at (0.5,2) {};
\node[class] (v1gm) at (-0.5,2) {};
\node[class] (v1r) at (0,3) {};
\begin{scope}[xshift=-2.5cm]
\node[class, lightgray] (v0) at (0,0) {};
\node at (0.5, 0.1) {$v^{kp}$};
\node[class, lightgray] (v0hp) at (0.5,1) {};
\node[class, lightgray] (v0hm) at (-0.5,1) {};
\node[class, lightgray] (v0gp) at (0.5,2) {};
\node[class, lightgray] (v0gm) at (-0.5,2) {};
\node[class, lightgray] (v0r) at (0,3) {};
\end{scope}

\draw (v1hm) -- ++(0.15,-0.15) -| (v1);
\draw (v1gm) -- ++(0.15,-0.15) -| (v1hp);
\draw (v1r) -- ++(0.15,-0.15) -| (v1gp);

\draw [decorate,decoration={brace,amplitude=0.20cm,mirror},cyan] (v0hp) -- (v1hm);
\draw [decorate,decoration={brace,amplitude=0.20cm,mirror},cyan] (v0gm) -- (v1gm);

\begin{scope}[xshift=7cm]
\node[class, lightgray] (v1) at (0,0) {};
\node at (0.8, 0.1) {$v^{-p+kp^2}$};
\node[class, lightgray] (v1hp) at (0.5,1) {};
\node[class, lightgray] (v1hm) at (-0.5,1) {};
\node[class] (v1gp) at (0.5,2) {};
\node[class, lightgray] (v1gm) at (-0.5,2) {};
\node[class] (v1r) at (0,3) {};
\begin{scope}[xshift=-2.5cm]
\node[class, lightgray] (v0) at (0,0) {};
\node at (0.95, 0.1) {$v^{-1-p+kp^2}$};
\node[class, lightgray] (v0hp) at (0.5,1) {};
\node[class, lightgray] (v0hm) at (-0.5,1) {};
\node[class, lightgray] (v0gp) at (0.5,2) {};
\node[class, lightgray] (v0gm) at (-0.5,2) {};
\node[class, lightgray] (v0r) at (0,3) {};
\end{scope}

\draw (v1r) -- ++(0.15,-0.15) -| (v1gp);
\draw [decorate,decoration={brace,amplitude=0.20cm,mirror},cyan] (v0r) -- (v1r);
\end{scope}

\end{tikzpicture}
\caption{%
Illustration of the ``short'' differentials, as well as extra cochain-level information in specific $v$--degrees.
Classes are marked gray where we don't assert any particular differential.
Congruences on $k$ are specified in the main text.
}
\label{ShortDifferentials}
\end{figure}

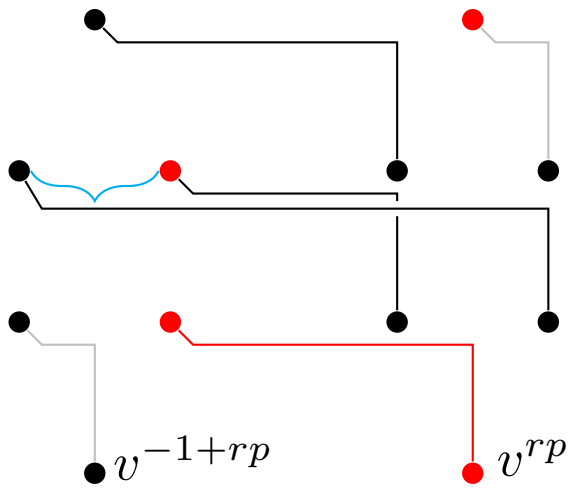
\begin{figure}[!htbp]
\begin{tikzpicture}
\tikzset{class/.style={circle, fill=black, inner sep=0.5mm}};
\begin{scope}[xshift=-2.5cm]
\node[class] (vm1) at (0,0) {};
\node at (0.65, 0.1) {$v^{-1+rp}$};
\node[class, red] (vm1hp) at (0.5,1) {};
\node[class] (vm1hm) at (-0.5,1) {};
\node[class, red] (vm1gp) at (0.5,2) {};
\node[class] (vm1gm) at (-0.5,2) {};
\node[class] (vm1r) at (0,3) {};
\end{scope}
\node[class, red] (v01) at (0,0) {};
\node at (0.40, 0.1) {$v^{rp}$};
\node[class] (v01hp) at (0.5,1) {};
\node[class] (v01hm) at (-0.5,1) {};
\node[class] (v01gp) at (0.5,2) {};
\node[class] (v01gm) at (-0.5,2) {};
\node[class, red] (v01r) at (0,3) {};
\draw[lightgray] (vm1hm) -- ++(0.15,-0.15) -| (vm1);
\draw (vm1gp) -- ++(0.15,-0.15) -| (v01hm);
\draw[lightgray] (v01r) -- ++(0.15,-0.15) -| (v01gp);
\draw (vm1r) -- ++(0.15,-0.15) -| (v01gm);
\draw[red] (vm1hp) -- ++(0.15,-0.15) -| (v01);
\draw[white, line width=0.10cm] (vm1gm) -- ++(0.15,-0.25) -| (v01hp);
\draw (vm1gm) -- ++(0.15,-0.25) -| (v01hp);
\draw [decorate,decoration={brace,amplitude=0.20cm,mirror},cyan] (vm1gm) -- (vm1gp);
\end{tikzpicture}
\caption{%
Illustration of the ``medium'' differentials and their extra cochain information.
Red indicates the image of $\P^0$.
Congruences on $r$ are specified in the main text.
}
\label{MediumDifferentials}
\end{figure}

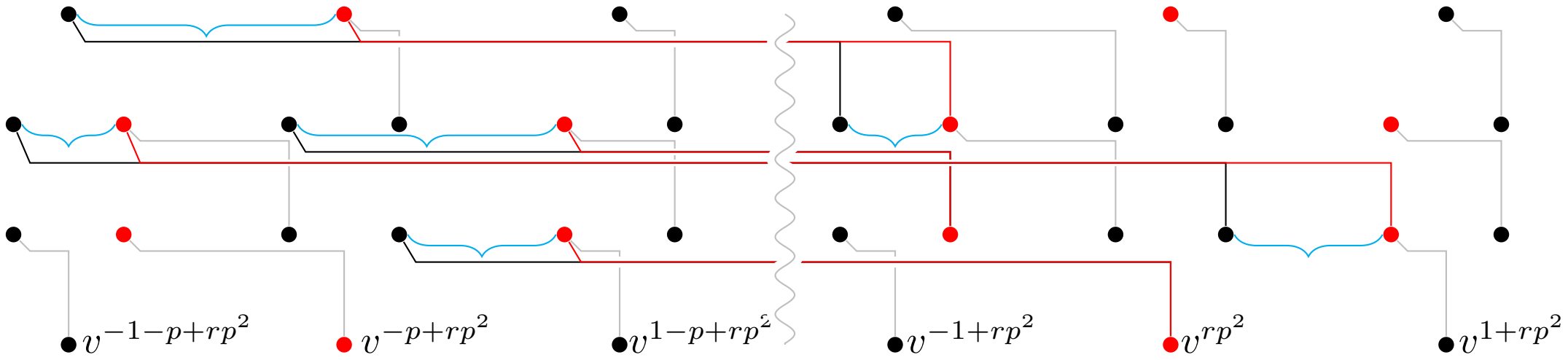
\begin{figure}[!htbp]
\begin{tikzpicture}
\tikzset{class/.style={circle, fill=black, inner sep=0.5mm}};
\begin{scope}[xshift=-2.5cm]
\node[class] (vmm1) at (0,0) {};
\node at (0.9, 0.1) {$v^{-1-p+rp^2}$};
\node[class, red] (vmm1hp) at (0.5,1) {};
\node[class] (vmm1hm) at (-0.5,1) {};
\node[class, red] (vmm1gp) at (0.5,2) {};
\node[class] (vmm1gm) at (-0.5,2) {};
\node[class] (vmm1r) at (0,3) {};
\end{scope}
\node[class, red] (v0m1) at (0,0) {};
\node at (0.75, 0.1) {$v^{-p+rp^2}$};
\node[class] (v0m1hp) at (0.5,1) {};
\node[class] (v0m1hm) at (-0.5,1) {};
\node[class] (v0m1gp) at (0.5,2) {};
\node[class] (v0m1gm) at (-0.5,2) {};
\node[class, red] (v0m1r) at (0,3) {};
\begin{scope}[xshift=2.5cm]
\node[class] (v1m1) at (0,0) {};
\node at (0.75, 0.1) {$v^{1-p+rp^2}$};
\node[class] (v1m1hp) at (0.5,1) {};
\node[class, red] (v1m1hm) at (-0.5,1) {};
\node[class] (v1m1gp) at (0.5,2) {};
\node[class, red] (v1m1gm) at (-0.5,2) {};
\node[class] (v1m1r) at (0,3) {};
\end{scope}
\begin{scope}[xshift=7.5cm]
\begin{scope}[xshift=-2.5cm]
\node[class] (vm01) at (0,0) {};
\node at (0.70, 0.1) {$v^{-1+rp^2}$};
\node[class, red] (vm01hp) at (0.5,1) {};
\node[class] (vm01hm) at (-0.5,1) {};
\node[class, red] (vm01gp) at (0.5,2) {};
\node[class] (vm01gm) at (-0.5,2) {};
\node[class] (vm01r) at (0,3) {};
\end{scope}
\node[class, red] (v001) at (0,0) {};
\node at (0.4, 0.1) {$v^{rp^2}$};
\node[class] (v001hp) at (0.5,1) {};
\node[class] (v001hm) at (-0.5,1) {};
\node[class] (v001gp) at (0.5,2) {};
\node[class] (v001gm) at (-0.5,2) {};
\node[class, red] (v001r) at (0,3) {};
\begin{scope}[xshift=2.5cm]
\node[class] (v101) at (0,0) {};
\node at (0.60, 0.1) {$v^{1+rp^2}$};
\node[class] (v101hp) at (0.5,1) {};
\node[class, red] (v101hm) at (-0.5,1) {};
\node[class] (v101gp) at (0.5,2) {};
\node[class, red] (v101gm) at (-0.5,2) {};
\node[class] (v101r) at (0,3) {};
\end{scope}
\end{scope}

\draw[lightgray] (vmm1hm) -- ++(0.15,-0.15) -| (vmm1);
\draw[lightgray] (vmm1gp) -- ++(0.15,-0.15) -| (v0m1hm);
\draw[lightgray] (v0m1r) -- ++(0.15,-0.15) -| (v0m1gp);
\draw[lightgray] (vmm1hp) -- ++(0.15,-0.15) -| (v0m1);
\draw[lightgray] (v1m1hm) -- ++(0.15,-0.15) -| (v1m1);
\draw[lightgray] (v1m1gm) -- ++(0.15,-0.15) -| (v1m1hp);
\draw[lightgray] (v1m1r) -- ++(0.15,-0.15) -| (v1m1gp);

\draw[lightgray] (vm01hm) -- ++(0.15,-0.15) -| (vm01);
\draw[lightgray] (vm01gp) -- ++(0.15,-0.15) -| (v001hm);
\draw[lightgray] (v001r) -- ++(0.15,-0.15) -| (v001gp);
\draw[lightgray] (vm01r) -- ++(0.15,-0.15) -| (v001gm);
\draw[lightgray] (v101hm) -- ++(0.15,-0.15) -| (v101);
\draw[lightgray] (v101gm) -- ++(0.15,-0.15) -| (v101hp);
\draw[lightgray] (v101r) -- ++(0.15,-0.15) -| (v101gp);

\draw[white, line width=0.10cm] (v0m1hp) -- ++(0.15,-0.25) -| (v001);
\draw (v0m1hp) -- ++(0.15,-0.25) -| (v001);
\draw [decorate,decoration={brace,amplitude=0.20cm,mirror},cyan] (v0m1hp) -- (v1m1hm);
\draw[red] (v1m1hm) -- ++(0.15,-0.25) -| (v001);

\draw[white, line width=0.06cm] (v0m1gm) -- ++(0.15,-0.25) -| (vm01hp);
\draw (v0m1gm) -- ++(0.15,-0.25) -| (vm01hp);
\draw [decorate,decoration={brace,amplitude=0.20cm,mirror},cyan] (v0m1gm) -- (v1m1gm);
\draw[red] (v1m1gm) -- ++(0.15,-0.25) -| (vm01hp);

\draw[white, line width=0.06cm] (vmm1gm) -- ++(0.15,-0.35) -| (v001hp);
\draw (vmm1gm) -- ++(0.15,-0.35) -| (v001hp);
\draw [decorate,decoration={brace,amplitude=0.20cm,mirror},cyan] (v001hp) -- (v101hm);
\draw [decorate,decoration={brace,amplitude=0.20cm,mirror},cyan] (vmm1gm) -- (vmm1gp);
\draw[red] (vmm1gp) -- ++(0.15,-0.35) -| (v101hm);

\draw[white, line width=0.10cm] (vmm1r) -- ++(0.15,-0.25) -| (vm01gm);
\draw (vmm1r) -- ++(0.15, -0.25) -| (vm01gm);
\draw [decorate,decoration={brace,amplitude=0.20cm,mirror},cyan] (vm01gm) -- (vm01gp);
\draw [decorate,decoration={brace,amplitude=0.20cm,mirror},cyan] (vmm1r) -- (v0m1r);
\draw[red] (v0m1r) -- ++(0.15, -0.25) -| (vm01gp);

\draw[decorate,decoration={coil,aspect=0},white,line width=0.15cm] (4,3) -- (4,0);
\draw[decorate,decoration={coil,aspect=0},lightgray] (4,3) -- (4,0);
\end{tikzpicture}
\caption{%
Illustration of the ``long'' differentials.
Gray indicates abbreviated space: there are medium and short differentials which we are skipping past because they do not participate here.
Here, the braces do not indicate new information, but rather the application of our two ``tricks'' used to modify the source or target of a differential.
In those cases, black hooks indicate the true differential, and red hooks the ingredient (often cohomologically null) provided by Frobenius.
The only long differential which is not elastic originates on the $1$--line at $h_+ v^{-1+p^2}$.
Congruences on $r$ are specified in the main text.
}
\label{LongDifferentials}
\end{figure}

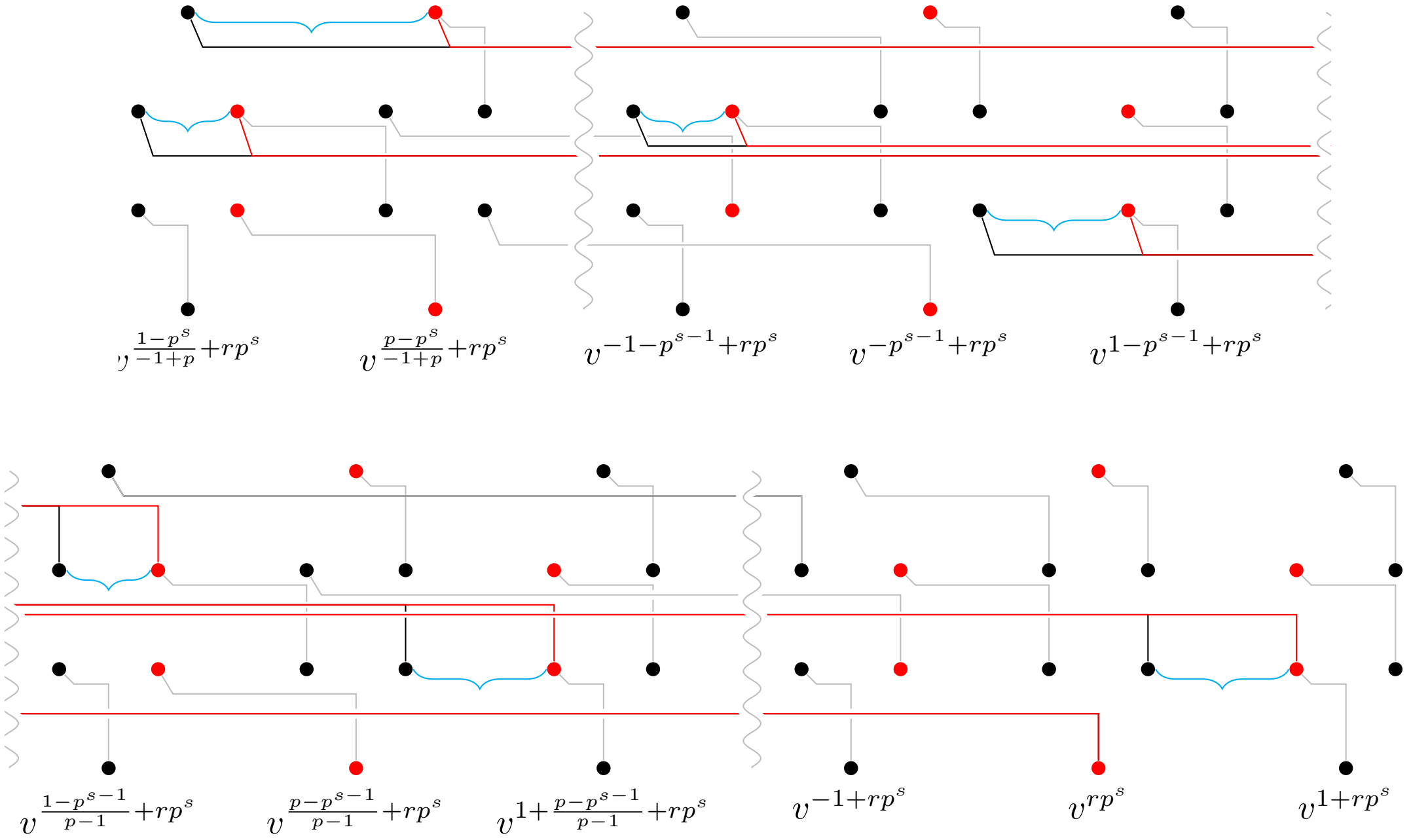
\begin{figure}[!htbp]
\begin{tikzpicture}%
\clip (-3.2,3.1) rectangle (9.05,-1.5);
\tikzset{class/.style={circle, fill=black, inner sep=0.5mm}};
\begin{scope}[xshift=-2.5cm]
\node[class] (vmmm1) at (0,0) {};
\node[below=0em of vmmm1] {$v^{\frac{1-p^s}{-1+p}+rp^s}$};
\node[class, red] (vmmm1hp) at (0.5,1) {};
\node[class] (vmmm1hm) at (-0.5,1) {};
\node[class, red] (vmmm1gp) at (0.5,2) {};
\node[class] (vmmm1gm) at (-0.5,2) {};
\node[class] (vmmm1r) at (0,3) {};
\end{scope}
\node[class, red] (v0mm1) at (0,0) {};
\node[below=0em of v0mm1] {$v^{\frac{p-p^s}{-1+p}+rp^s}$};
\node[class] (v0mm1hp) at (0.5,1) {};
\node[class] (v0mm1hm) at (-0.5,1) {};
\node[class] (v0mm1gp) at (0.5,2) {};
\node[class] (v0mm1gm) at (-0.5,2) {};
\node[class, red] (v0mm1r) at (0,3) {};
\begin{scope}[xshift=5cm]
\begin{scope}[xshift=-2.5cm]
\node[class] (vm0m1) at (0,0) {};
\node[below=0 of vm0m1] {$v^{-1-p^{s-1}+rp^s}$};
\node[class, red] (vm0m1hp) at (0.5,1) {};
\node[class] (vm0m1hm) at (-0.5,1) {};
\node[class, red] (vm0m1gp) at (0.5,2) {};
\node[class] (vm0m1gm) at (-0.5,2) {};
\node[class] (vm0m1r) at (0,3) {};
\end{scope}
\node[class, red] (v00m1) at (0,0) {};
\node[below=0 of v00m1] {$v^{-p^{s-1}+rp^s}$};
\node[class] (v00m1hp) at (0.5,1) {};
\node[class] (v00m1hm) at (-0.5,1) {};
\node[class] (v00m1gp) at (0.5,2) {};
\node[class] (v00m1gm) at (-0.5,2) {};
\node[class, red] (v00m1r) at (0,3) {};
\begin{scope}[xshift=2.5cm]
\node[class] (v10m1) at (0,0) {};
\node[below=0 of v10m1] {$v^{1-p^{s-1}+rp^s}$};
\node[class] (v10m1hp) at (0.5,1) {};
\node[class, red] (v10m1hm) at (-0.5,1) {};
\node[class] (v10m1gp) at (0.5,2) {};
\node[class, red] (v10m1gm) at (-0.5,2) {};
\node[class] (v10m1r) at (0,3) {};
\end{scope}
\end{scope}
\begin{scope}[xshift=12.5cm]
\begin{scope}[xshift=-2.5cm]
\node[class] (vmm01) at (0,0) {};
\node[below=0 of vmm01] {$v^{\frac{1-p^{s-1}}{p-1}+rp^s}$};
\node[class, red] (vmm01hp) at (0.5,1) {};
\node[class] (vmm01hm) at (-0.5,1) {};
\node[class, red] (vmm01gp) at (0.5,2) {};
\node[class] (vmm01gm) at (-0.5,2) {};
\node[class] (vmm01r) at (0,3) {};
\end{scope}
\node[class, red] (v0m01) at (0,0) {};
\node[below=0 of v0m01] {$v^{\frac{p-p^{s-1}}{p-1} + rp^s}$};
\node[class] (v0m01hp) at (0.5,1) {};
\node[class] (v0m01hm) at (-0.5,1) {};
\node[class] (v0m01gp) at (0.5,2) {};
\node[class] (v0m01gm) at (-0.5,2) {};
\node[class, red] (v0m01r) at (0,3) {};
\begin{scope}[xshift=2.5cm]
\node[class] (v1m01) at (0,0) {};
\node[below=0 of v1m01] {$v^{1 + \frac{p-p^{s-1}}{p-1} + rp^s}$};
\node[class] (v1m01hp) at (0.5,1) {};
\node[class, red] (v1m01hm) at (-0.5,1) {};
\node[class] (v1m01gp) at (0.5,2) {};
\node[class, red] (v1m01gm) at (-0.5,2) {};
\node[class] (v1m01r) at (0,3) {};
\end{scope}
\end{scope}
\begin{scope}[xshift=20cm]
\begin{scope}[xshift=-2.5cm]
\node[class] (vm001) at (0,0) {};
\node[below=0 of vm001] {$v^{-1+rp^s}$};
\node[class, red] (vm001hp) at (0.5,1) {};
\node[class] (vm001hm) at (-0.5,1) {};
\node[class, red] (vm001gp) at (0.5,2) {};
\node[class] (vm001gm) at (-0.5,2) {};
\node[class] (vm001r) at (0,3) {};
\end{scope}
\node[class, red] (v0001) at (0,0) {};
\node[below=0em of v0001] {$v^{rp^s}$};
\node[class] (v0001hp) at (0.5,1) {};
\node[class] (v0001hm) at (-0.5,1) {};
\node[class] (v0001gp) at (0.5,2) {};
\node[class] (v0001gm) at (-0.5,2) {};
\node[class, red] (v0001r) at (0,3) {};
\begin{scope}[xshift=2.5cm]
\node[class] (v1001) at (0,0) {};
\node[below=0em of v1001] {$v^{1+rp^s}$};
\node[class] (v1001hp) at (0.5,1) {};
\node[class, red] (v1001hm) at (-0.5,1) {};
\node[class] (v1001gp) at (0.5,2) {};
\node[class, red] (v1001gm) at (-0.5,2) {};
\node[class] (v1001r) at (0,3) {};
\end{scope}
\end{scope}

\draw[lightgray] (v1001hm) -- ++(0.15,-0.15) -| (v1001);
\draw[lightgray] (vm001hm) -- ++(0.15,-0.15) -| (vm001);
\draw[lightgray] (v1m01hm) -- ++(0.15,-0.15) -| (v1m01);
\draw[lightgray] (vmm01hm) -- ++(0.15,-0.15) -| (vmm01);
\draw[lightgray] (v10m1hm) -- ++(0.15,-0.15) -| (v10m1);
\draw[lightgray] (vm0m1hm) -- ++(0.15,-0.15) -| (vm0m1);
\draw[lightgray] (vmmm1hm) -- ++(0.15,-0.15) -| (vmmm1);
\draw[white, line width=0.06cm] (vmm01hp) -- ++(0.15,-0.25) -| (v0m01);
\draw[lightgray] (vmm01hp) -- ++(0.15,-0.25) -| (v0m01);
\draw[white, line width=0.06cm] (vmmm1hp) -- ++(0.15,-0.25) -| (v0mm1);
\draw[lightgray] (vmmm1hp) -- ++(0.15,-0.25) -| (v0mm1);
\draw[white, line width=0.06cm] (v0mm1hp) -- ++(0.15,-0.35) -| (v00m1);
\draw[lightgray] (v0mm1hp) -- ++(0.15,-0.35) -| (v00m1);
\draw[white, line width=0.10cm] (v00m1hp) -- ++(0.15,-0.45) -| (v0001);
\draw (v00m1hp) -- ++(0.15,-0.45) -| (v0001);
\draw[red] (v10m1hm) -- ++(0.15,-0.45) -| (v0001);
\draw [decorate,decoration={brace,amplitude=0.20cm,mirror},cyan] (v0001hp) -- (v1001hm);

\draw[lightgray] (v1001gm) -- ++(0.15,-0.15) -| (v1001hp);
\draw[lightgray] (vm001gp) -- ++(0.15,-0.15) -| (v0001hm);
\draw[lightgray] (v1m01gm) -- ++(0.15,-0.15) -| (v1m01hp);
\draw[lightgray] (vmm01gp) -- ++(0.15,-0.15) -| (v0m01hm);
\draw[lightgray] (v10m1gm) -- ++(0.15,-0.15) -| (v10m1hp);
\draw[lightgray] (vm0m1gp) -- ++(0.15,-0.15) -| (v00m1hm);
\draw[lightgray] (vmmm1gp) -- ++(0.15,-0.15) -| (v0mm1hm);
\draw[white, line width=0.10cm] (v0mm1gm) -- ++(0.15,-0.25) -| (vm0m1hp);
\draw[lightgray] (v0mm1gm) -- ++(0.15,-0.25) -| (vm0m1hp);
\draw[white, line width=0.10cm] (v0m01gm) -- ++(0.15,-0.25) -| (vm001hp);
\draw[lightgray] (v0m01gm) -- ++(0.15,-0.25) -| (vm001hp);
\draw[white, line width=0.06cm] (vm0m1gm) -- ++(0.15,-0.35) -| (v0m01hp);
\draw (vm0m1gm) -- ++(0.15,-0.35) -| (v0m01hp);
\draw[red] (vm0m1gp) -- ++(0.15,-0.35) -| (v1m01hm);
\draw [decorate,decoration={brace,amplitude=0.20cm,mirror},cyan] (v0m01hp) -- (v1m01hm);
\draw [decorate,decoration={brace,amplitude=0.20cm,mirror},cyan] (vm0m1gm) -- (vm0m1gp);

\draw[white, line width=0.06cm] (vmmm1gm) -- ++(0.15,-0.45) -| (v0001hp);
\draw (vmmm1gm) -- ++(0.15,-0.45) -| (v0001hp);
\draw[red] (vmmm1gp) -- ++(0.15,-0.45) -| (v1001hm);
\draw [decorate,decoration={brace,amplitude=0.20cm,mirror},cyan] (v00m1hp) -- (v10m1hm);
\draw [decorate,decoration={brace,amplitude=0.20cm,mirror},cyan] (vmmm1gm) -- (vmmm1gp);

\draw[lightgray] (v1001r) -- ++(0.15,-0.15) -| (v1001gp);
\draw[lightgray] (v0001r) -- ++(0.15,-0.15) -| (v0001gp);
\draw[lightgray] (v1m01r) -- ++(0.15,-0.15) -| (v1m01gp);
\draw[lightgray] (v0m01r) -- ++(0.15,-0.15) -| (v0m01gp);
\draw[lightgray] (v10m1r) -- ++(0.15,-0.15) -| (v10m1gp);
\draw[lightgray] (v00m1r) -- ++(0.15,-0.15) -| (v00m1gp);
\draw[lightgray] (v0mm1r) -- ++(0.15,-0.15) -| (v0mm1gp);

\draw[white, line width=0.06cm] (vm0m1r) -- ++(0.15,-0.25) -| (v00m1gm);
\draw[lightgray] (vm0m1r) -- ++(0.15,-0.25) -| (v00m1gm);
\draw[white, line width=0.06cm] (vm001r) -- ++(0.15,-0.25) -| (v0001gm);
\draw[lightgray] (vm001r) -- ++(0.15,-0.25) -| (v0001gm);

\draw (vmm01r) -- ++(0.15,-0.25) -| (vm001gm);
\draw[lightgray] (vmm01r) -- ++(0.15,-0.25) -| (vm001gm);

\draw[white, line width=0.06cm] (vmmm1r) -- ++(0.15,-0.35) -| (vmm01gm);
\draw (vmmm1r) -- ++(0.15,-0.35) -| (vmm01gm);
\draw[red] (v0mm1r) -- ++(0.15,-0.35) -| (vmm01gp);
\draw [decorate,decoration={brace,amplitude=0.20cm,mirror},cyan] (vmm01gm) -- (vmm01gp);
\draw [decorate,decoration={brace,amplitude=0.20cm,mirror},cyan] (vmmm1r) -- (v0mm1r);

\draw[decorate,decoration={coil,aspect=0},white,line width=0.15cm] (1.5,3) -- (1.5,0);
\draw[decorate,decoration={coil,aspect=0},lightgray] (1.5,3) -- (1.5,0);
\draw[decorate,decoration={coil,aspect=0},white,line width=0.15cm] (9,3) -- (9,0);
\draw[decorate,decoration={coil,aspect=0},lightgray] (9,3) -- (9,0);
\draw[decorate,decoration={coil,aspect=0},white,line width=0.15cm] (16.5,3) -- (16.5,0);
\draw[decorate,decoration={coil,aspect=0},lightgray] (16.5,3) -- (16.5,0);
\end{tikzpicture}

\begin{tikzpicture}%
\clip (8.95,3.1) rectangle (23.5,-0.8);
\tikzset{class/.style={circle, fill=black, inner sep=0.5mm}};
\begin{scope}[xshift=-2.5cm]
\node[class] (vmmm1) at (0,0) {};
\node[below=0em of vmmm1] {$v^{\frac{1-p^s}{-1+p}+rp^s}$};
\node[class, red] (vmmm1hp) at (0.5,1) {};
\node[class] (vmmm1hm) at (-0.5,1) {};
\node[class, red] (vmmm1gp) at (0.5,2) {};
\node[class] (vmmm1gm) at (-0.5,2) {};
\node[class] (vmmm1r) at (0,3) {};
\end{scope}
\node[class, red] (v0mm1) at (0,0) {};
\node[below=0em of v0mm1] {$v^{\frac{p-p^s}{-1+p}+rp^s}$};
\node[class] (v0mm1hp) at (0.5,1) {};
\node[class] (v0mm1hm) at (-0.5,1) {};
\node[class] (v0mm1gp) at (0.5,2) {};
\node[class] (v0mm1gm) at (-0.5,2) {};
\node[class, red] (v0mm1r) at (0,3) {};
\begin{scope}[xshift=5cm]
\begin{scope}[xshift=-2.5cm]
\node[class] (vm0m1) at (0,0) {};
\node[below=0 of vm0m1] {$v^{-1-p^{s-1}+rp^s}$};
\node[class, red] (vm0m1hp) at (0.5,1) {};
\node[class] (vm0m1hm) at (-0.5,1) {};
\node[class, red] (vm0m1gp) at (0.5,2) {};
\node[class] (vm0m1gm) at (-0.5,2) {};
\node[class] (vm0m1r) at (0,3) {};
\end{scope}
\node[class, red] (v00m1) at (0,0) {};
\node[below=0 of v00m1] {$v^{-p^{s-1}+rp^s}$};
\node[class] (v00m1hp) at (0.5,1) {};
\node[class] (v00m1hm) at (-0.5,1) {};
\node[class] (v00m1gp) at (0.5,2) {};
\node[class] (v00m1gm) at (-0.5,2) {};
\node[class, red] (v00m1r) at (0,3) {};
\begin{scope}[xshift=2.5cm]
\node[class] (v10m1) at (0,0) {};
\node[below=0 of v10m1] {$v^{1-p^{s-1}+rp^s}$};
\node[class] (v10m1hp) at (0.5,1) {};
\node[class, red] (v10m1hm) at (-0.5,1) {};
\node[class] (v10m1gp) at (0.5,2) {};
\node[class, red] (v10m1gm) at (-0.5,2) {};
\node[class] (v10m1r) at (0,3) {};
\end{scope}
\end{scope}
\begin{scope}[xshift=12.5cm]
\begin{scope}[xshift=-2.5cm]
\node[class] (vmm01) at (0,0) {};
\node[below=0 of vmm01] {$v^{\frac{1-p^{s-1}}{p-1}+rp^s}$};
\node[class, red] (vmm01hp) at (0.5,1) {};
\node[class] (vmm01hm) at (-0.5,1) {};
\node[class, red] (vmm01gp) at (0.5,2) {};
\node[class] (vmm01gm) at (-0.5,2) {};
\node[class] (vmm01r) at (0,3) {};
\end{scope}
\node[class, red] (v0m01) at (0,0) {};
\node[below=0 of v0m01] {$v^{\frac{p-p^{s-1}}{p-1} + rp^s}$};
\node[class] (v0m01hp) at (0.5,1) {};
\node[class] (v0m01hm) at (-0.5,1) {};
\node[class] (v0m01gp) at (0.5,2) {};
\node[class] (v0m01gm) at (-0.5,2) {};
\node[class, red] (v0m01r) at (0,3) {};
\begin{scope}[xshift=2.5cm]
\node[class] (v1m01) at (0,0) {};
\node[below=0 of v1m01] {$v^{1 + \frac{p-p^{s-1}}{p-1} + rp^s}$};
\node[class] (v1m01hp) at (0.5,1) {};
\node[class, red] (v1m01hm) at (-0.5,1) {};
\node[class] (v1m01gp) at (0.5,2) {};
\node[class, red] (v1m01gm) at (-0.5,2) {};
\node[class] (v1m01r) at (0,3) {};
\end{scope}
\end{scope}
\begin{scope}[xshift=20cm]
\begin{scope}[xshift=-2.5cm]
\node[class] (vm001) at (0,0) {};
\node[below=0 of vm001] {$v^{-1+rp^s}$};
\node[class, red] (vm001hp) at (0.5,1) {};
\node[class] (vm001hm) at (-0.5,1) {};
\node[class, red] (vm001gp) at (0.5,2) {};
\node[class] (vm001gm) at (-0.5,2) {};
\node[class] (vm001r) at (0,3) {};
\end{scope}
\node[class, red] (v0001) at (0,0) {};
\node[below=0em of v0001] {$v^{rp^s}$};
\node[class] (v0001hp) at (0.5,1) {};
\node[class] (v0001hm) at (-0.5,1) {};
\node[class] (v0001gp) at (0.5,2) {};
\node[class] (v0001gm) at (-0.5,2) {};
\node[class, red] (v0001r) at (0,3) {};
\begin{scope}[xshift=2.5cm]
\node[class] (v1001) at (0,0) {};
\node[below=0em of v1001] {$v^{1+rp^s}$};
\node[class] (v1001hp) at (0.5,1) {};
\node[class, red] (v1001hm) at (-0.5,1) {};
\node[class] (v1001gp) at (0.5,2) {};
\node[class, red] (v1001gm) at (-0.5,2) {};
\node[class] (v1001r) at (0,3) {};
\end{scope}
\end{scope}

\draw[lightgray] (v1001hm) -- ++(0.15,-0.15) -| (v1001);
\draw[lightgray] (vm001hm) -- ++(0.15,-0.15) -| (vm001);
\draw[lightgray] (v1m01hm) -- ++(0.15,-0.15) -| (v1m01);
\draw[lightgray] (vmm01hm) -- ++(0.15,-0.15) -| (vmm01);
\draw[lightgray] (v10m1hm) -- ++(0.15,-0.15) -| (v10m1);
\draw[lightgray] (vm0m1hm) -- ++(0.15,-0.15) -| (vm0m1);
\draw[lightgray] (vmmm1hm) -- ++(0.15,-0.15) -| (vmmm1);
\draw[white, line width=0.06cm] (vmm01hp) -- ++(0.15,-0.25) -| (v0m01);
\draw[lightgray] (vmm01hp) -- ++(0.15,-0.25) -| (v0m01);
\draw[white, line width=0.06cm] (vmmm1hp) -- ++(0.15,-0.25) -| (v0mm1);
\draw[lightgray] (vmmm1hp) -- ++(0.15,-0.25) -| (v0mm1);
\draw[white, line width=0.06cm] (v0mm1hp) -- ++(0.15,-0.35) -| (v00m1);
\draw[lightgray] (v0mm1hp) -- ++(0.15,-0.35) -| (v00m1);
\draw[white, line width=0.10cm] (v00m1hp) -- ++(0.15,-0.45) -| (v0001);
\draw (v00m1hp) -- ++(0.15,-0.45) -| (v0001);
\draw[red] (v10m1hm) -- ++(0.15,-0.45) -| (v0001);
\draw [decorate,decoration={brace,amplitude=0.20cm,mirror},cyan] (v0001hp) -- (v1001hm);

\draw[lightgray] (v1001gm) -- ++(0.15,-0.15) -| (v1001hp);
\draw[lightgray] (vm001gp) -- ++(0.15,-0.15) -| (v0001hm);
\draw[lightgray] (v1m01gm) -- ++(0.15,-0.15) -| (v1m01hp);
\draw[lightgray] (vmm01gp) -- ++(0.15,-0.15) -| (v0m01hm);
\draw[lightgray] (v10m1gm) -- ++(0.15,-0.15) -| (v10m1hp);
\draw[lightgray] (vm0m1gp) -- ++(0.15,-0.15) -| (v00m1hm);
\draw[lightgray] (vmmm1gp) -- ++(0.15,-0.15) -| (v0mm1hm);
\draw[white, line width=0.10cm] (v0mm1gm) -- ++(0.15,-0.25) -| (vm0m1hp);
\draw[lightgray] (v0mm1gm) -- ++(0.15,-0.25) -| (vm0m1hp);
\draw[white, line width=0.10cm] (v0m01gm) -- ++(0.15,-0.25) -| (vm001hp);
\draw[lightgray] (v0m01gm) -- ++(0.15,-0.25) -| (vm001hp);
\draw[white, line width=0.06cm] (vm0m1gm) -- ++(0.15,-0.35) -| (v0m01hp);
\draw (vm0m1gm) -- ++(0.15,-0.35) -| (v0m01hp);
\draw[red] (vm0m1gp) -- ++(0.15,-0.35) -| (v1m01hm);
\draw [decorate,decoration={brace,amplitude=0.20cm,mirror},cyan] (v0m01hp) -- (v1m01hm);
\draw [decorate,decoration={brace,amplitude=0.20cm,mirror},cyan] (vm0m1gm) -- (vm0m1gp);

\draw[white, line width=0.06cm] (vmmm1gm) -- ++(0.15,-0.45) -| (v0001hp);
\draw (vmmm1gm) -- ++(0.15,-0.45) -| (v0001hp);
\draw[red] (vmmm1gp) -- ++(0.15,-0.45) -| (v1001hm);
\draw [decorate,decoration={brace,amplitude=0.20cm,mirror},cyan] (v00m1hp) -- (v10m1hm);
\draw [decorate,decoration={brace,amplitude=0.20cm,mirror},cyan] (vmmm1gm) -- (vmmm1gp);

\draw[lightgray] (v1001r) -- ++(0.15,-0.15) -| (v1001gp);
\draw[lightgray] (v0001r) -- ++(0.15,-0.15) -| (v0001gp);
\draw[lightgray] (v1m01r) -- ++(0.15,-0.15) -| (v1m01gp);
\draw[lightgray] (v0m01r) -- ++(0.15,-0.15) -| (v0m01gp);
\draw[lightgray] (v10m1r) -- ++(0.15,-0.15) -| (v10m1gp);
\draw[lightgray] (v00m1r) -- ++(0.15,-0.15) -| (v00m1gp);
\draw[lightgray] (v0mm1r) -- ++(0.15,-0.15) -| (v0mm1gp);

\draw[white, line width=0.06cm] (vm0m1r) -- ++(0.15,-0.25) -| (v00m1gm);
\draw[lightgray] (vm0m1r) -- ++(0.15,-0.25) -| (v00m1gm);
\draw[white, line width=0.06cm] (vm001r) -- ++(0.15,-0.25) -| (v0001gm);
\draw[lightgray] (vm001r) -- ++(0.15,-0.25) -| (v0001gm);

\draw (vmm01r) -- ++(0.15,-0.25) -| (vm001gm);
\draw[lightgray] (vmm01r) -- ++(0.15,-0.25) -| (vm001gm);

\draw[white, line width=0.06cm] (vmmm1r) -- ++(0.15,-0.35) -| (vmm01gm);
\draw (vmmm1r) -- ++(0.15,-0.35) -| (vmm01gm);
\draw[red] (v0mm1r) -- ++(0.15,-0.35) -| (vmm01gp);
\draw [decorate,decoration={brace,amplitude=0.20cm,mirror},cyan] (vmm01gm) -- (vmm01gp);
\draw [decorate,decoration={brace,amplitude=0.20cm,mirror},cyan] (vmmm1r) -- (v0mm1r);

\draw[decorate,decoration={coil,aspect=0},white,line width=0.15cm] (1.5,3) -- (1.5,0);
\draw[decorate,decoration={coil,aspect=0},lightgray] (1.5,3) -- (1.5,0);
\draw[decorate,decoration={coil,aspect=0},white,line width=0.15cm] (9,3) -- (9,0);
\draw[decorate,decoration={coil,aspect=0},lightgray] (9,3) -- (9,0);
\draw[decorate,decoration={coil,aspect=0},white,line width=0.15cm] (16.5,3) -- (16.5,0);
\draw[decorate,decoration={coil,aspect=0},lightgray] (16.5,3) -- (16.5,0);
\end{tikzpicture}
\caption{%
Illustration of the ``elastic'' differentials at $s \ge 3$.
Every new differential is built from some previous (i.e., ``$s-1$'') differential via $\P^0$, modified by a fixed (i.e., $s$--independent) set of corrections indicated by blue braces.
Congruences on $r$ are specified in the main text.
}
\label{ElasticDifferentials}
\end{figure}

\end{document}